\documentclass[11pt,reqno]{article}
\usepackage{amsmath}
\usepackage{amsthm}
\usepackage{amssymb}
\usepackage{amsfonts}
\usepackage{cases}
\usepackage{graphicx}
\usepackage{xcolor}
\usepackage[margin=1in]{geometry}
\usepackage[utf8]{inputenc}
\usepackage{verbatim}
\usepackage{caption,subcaption}
\usepackage[colorlinks,citecolor=blue,urlcolor=blue]{hyperref}
\usepackage{bm}
\usepackage{enumitem}

\allowdisplaybreaks
\numberwithin{equation}{section}

\newtheorem{Remark}{Remark}[section]
\newtheorem{Theorem}{Theorem}[section]
\newtheorem{Lemma}{Lemma}[section]
\newtheorem{Proposition}{Proposition}[section]
\newtheorem{Corollary}{Corollary}[section]
\newtheorem{Assumption}{Assumption}[section]
\newtheorem{Example}{Example}[section]
\newcommand{\be}{\begin{equation}}
\newcommand{\ee}{\end{equation}}
\newcommand{\bee}{\begin{equation*}}
\newcommand{\eee}{\end{equation*}}
\newcommand{\bi}{\begin{itemize}}
\newcommand{\ei}{\end{itemize}}
\DeclareMathOperator{\tr}{tr}

\def \E{\mathbb{E}}
\def \F{\mathbb{F}}
\def \N{\mathbb{N}}
\def \P{\mathbb{P}}
\def \R{\mathbb{R}}
\def \T{\mathbb{T}}
\def \Lc{{\mathcal L}}
\def \Cc{{\mathcal C}}
\def \Fc{{\mathcal F}}
\def \eps{\varepsilon}

\title{Increasing-Cap Policy Iteration for Multidimensional Optimal Stopping}

\author{
Zhenhua Wang\thanks{Zhongtai Securities Institute for Financial Studies, Shandong University. E-mail: \texttt{zhenhuaw@sdu.edu.cn}}\quad\quad Zhou Zhou\thanks{School of Mathematics and Statistics, University of Sydney. E-mail: \texttt{zhou.zhou@sydney.edu.au}}
}

\begin{document}
\date{}
\maketitle

\begin{abstract}
	We propose an increasing-cap policy iteration (ICPI) algorithm for finite-horizon optimal stopping problems under multi-dimensional diffusions. The algorithm imposes an upper bound on the stopping intensity and progressively increases this bound over the iterations. Although the resulting value functions increase monotonically, we show that they may converge to a suboptimal limit if the upper bounds grow too rapidly. Our main result characterizes precisely the growth conditions under which ICPI converges. For a nondecreasing sequence of upper bounds $(K_n)_{n\geq1}$, we prove that the value functions generated by ICPI converge uniformly to the optimal stopping value for every problem under consideration if and only if $K_n\to\infty$ and $\sum_{n=1}^\infty\ln(1+K_n)/K_n=\infty$. Under the same conditions, the induced stopping times increase almost surely to the minimal optimal stopping time. When $K_n$ tends to infinity with uniformly bounded increments, we derive a uniform convergence rate of order $1/K_n$ for the value functions. Under the additional assumption of uniform ellipticity, we further establish strong convergence of the value functions in local parabolic Sobolev spaces and uniform convergence of their spatial gradients at a rate of order $1/\sqrt{K_n}$. Both rates are sharp for linearly increasing upper bounds.
\end{abstract}

\section{Introduction}\label{sec:intro}

In many optimal stopping problems arising in mathematical finance and economics, the decision maker needs to determine when to exercise an option, liquidate an asset or undertake an investment. A well-known approach is to introduce the stopping intensity as a control variable. Restricting this intensity to the interval $[0,K]$ gives rise to a family of auxiliary stochastic control problems indexed by the cap $K$. As the upper bound $K$ tends to infinity, the optimal value functions of the auxiliary control problems converge, under suitable conditions, to the value function of the original optimal stopping problem. We refer to \cite{GS} for a general formulation of randomized stopping and its application to controlled diffusion processes, and to \cite{DKY} for the intensity-based formulation of optimal stopping problems in finance and its connection with the penalty method.

From the perspective of partial differential equations (PDEs), the optimization over all stopping intensities taking values in $[0,K]$ gives rise to a penalized equation associated with the obstacle problem. The penalty method for finite-horizon optimal stopping problems of Markov processes has been studied in \cite{St11,St12}. In particular, Theorem~3 in \cite{St12} provides a stochastic control representation of the solution to the penalty equation, allowing the payoff at the terminal time to differ from the reward for early stopping. In the framework of backward stochastic differential equations (BSDEs), the connection among reflected BSDEs, optimal stopping problems and viscosity solutions to the associated obstacle problems was established in \cite{EK}. It is also interesting to observe that the restriction on the stopping intensity admits an interpretation in terms of the decision maker's opportunities to stop. In fact, it was shown in Theorem~1.2 and Proposition~4.1 of \cite{Liang} that the solution to a penalized BSDE can be characterized by an optimal stopping problem in which stopping is allowed only at the arrival times of a Poisson process, as well as by a stochastic control problem with two possible choices of the intensity. For optimal stopping at Poisson arrival times and the convergence analysis as the arrival rate tends to infinity, see \cite{DW}. 

For each fixed $K$, one can solve the auxiliary stochastic control problem by classical policy iteration. Given the value function under the current policy, one takes the stopping intensity to be $K$ whenever the reward for immediate stopping is greater than or equal to the value function and zero otherwise. The value function under the updated policy can then be obtained by solving a linear equation. In the context of optimal stopping, the iterative construction of optimal stopping times has been investigated in \cite{KS} for Bermudan options and in \cite{DLSV} when the opportunities to stop arrive randomly. In these studies, the exercise dates or the law governing their arrivals are fixed throughout the iteration.

Recently, the study of policy iteration for optimal stopping has also attracted considerable attention in continuous-time reinforcement learning. Under entropy regularization, the policy improvement property and the convergence rate of policy iteration have been studied in \cite{Dong,DSXZ}. For the entropy-regularized penalization of reflected BSDEs, Theorem~3.2 in \cite{CFL} gives a factorial convergence rate of policy iteration for a fixed truncation parameter. Closely related to the present paper is the recent work \cite{BHW}, in which the stopping intensity is restricted to the interval $[M^{-1},M]$. Based on a performance difference formula, Proposition~4.1 and Lemma~4.5 therein yield the policy improvement property, and Theorem~4.6 further establishes the factorial convergence of policy iteration for each fixed $M$. Moreover, Lemma~4.3 in \cite{BHW} shows how to construct a stopping time for the original problem from the value function under a given intensity.

In view of the aforementioned studies, a natural way to approximate the optimal stopping value is to apply policy iteration for a fixed cap $K$ and increase $K$ after sufficiently many iterations. As each policy evaluation amounts to solving a linear equation over the entire time horizon, it is desirable to reduce the number of evaluations required at each cap.

In this paper, we propose a policy iteration algorithm for optimal stopping, which we call \emph{increasing-cap policy iteration} (ICPI). Given a nondecreasing sequence of caps $(K_n)_{n\in\N}$, we use the value function $V^{n-1}$ obtained at the preceding iteration to improve the policy over $[0,K_n]$. We evaluate the updated policy once to obtain $V^n$ and then proceed directly to $K_{n+1}$. In particular, when $K_{n+1}>K_n$ for all $n$, the algorithm requires only one policy evaluation at each cap. It is then natural to ask how fast the cap on the stopping intensity can increase while preserving convergence to the optimal value function of the original stopping problem.

Let $W_K$ denote the optimal value function of the auxiliary control problem with cap $K$, and let $V$ denote the optimal stopping value function. As $K$ increases, the interval of admissible intensities expands and $W_K$ increases to $V$. Moreover, since the preceding policy remains admissible at the next iteration, the policy improvement property still holds for ICPI. Somewhat surprisingly, even when $K_n\to\infty$, the nondecreasing sequence $(V^n)_{n\geq0}$ may converge to a strictly suboptimal value at some initial state. To see the difficulty, suppose that the immediate stopping reward $f(t,x)$ satisfies $V^{n-1}(t,x)\leq f(t,x)<V(t,x)$. At such a point, ICPI selects the largest admissible intensity $K_n$, although it is optimal to continue. If this occurs over a time interval, a large $K_n$ may substantially reduce the probability of receiving a favorable reward later on. In Proposition~\ref{prop:fail}, we show that this difficulty arises even when the running reward is a smooth function of time and both the stopping and terminal rewards vanish.

It is worth mentioning that the approximation error associated with the penalty method has been extensively studied. For American options, the impact of the regularity of the payoff on the pricing and hedging errors was investigated in \cite{HRW}, where an integral estimate for the spatial derivative was also obtained. For high-dimensional optimal stopping problems, the penalization error was studied together with the discretization and approximation errors in \cite{PWWX}. In the setting of reflected BSDEs, \cite{GW} established the convergence rate of order one for the continuous penalization scheme when the increasing process admits a bounded density. In the numerical analysis literature, policy iteration has been employed in \cite{RW} for the discretized complementarity problem arising from American option pricing. In \cite{RZ}, the authors derived penalty error estimates for nonlocal variational inequalities and studied the convergence of policy iteration for the discretized penalized equation.

The idea of increasing the penalty parameter during the computation is also related to continuation methods. In Section~5 of \cite{IK} and Section~7 of \cite{RZ20}, the solution obtained with a smaller penalty parameter serves as the initial guess for a larger one. In the inexact path-following method of \cite[Section~6.2]{HK}, the penalty parameter is updated once the iterates enter a prescribed neighborhood of the solution path. In ICPI, the sequence $(K_n)_{n\in\N}$ is prescribed in advance. We perform a single policy improvement and evaluation at each iteration, without imposing an accuracy requirement for the auxiliary problem at $K_n$. The estimate $0\leq V-W_{K_n}\leq A_0/K_n$, with $A_0$ defined in \eqref{eq:constants}, controls the penalty error. For ICPI, we must also estimate $W_{K_n}-V^n$. As shown in Example~\ref{ex:constant}, the total error $V-V^n$ may exceed $A_0/K_n$.

Our methodology and main contributions can be summarized as follows.

Firstly, we characterize the growth of the caps for which ICPI converges to the optimal stopping value. Theorem~\ref{thm:main} shows that $V^n$ converges to $V$ uniformly for every problem satisfying Assumption~\ref{ass:data} if and only if
\begin{equation}\label{eq1}
 K_n\to\infty\quad\text{and}\quad\sum_{n=1}^{\infty}\frac{\ln(1+K_n)}{K_n}=\infty.
\end{equation}
To the best of our knowledge, this is the first necessary and sufficient condition for convergence to the optimal stopping value when the intensity cap varies along a single sequence of policy improvements and evaluations.

Thanks to the policy improvement property, a direct summation of the one-step estimates yields the convergence when $K_n\to\infty$ and $\sum_{n=1}^{\infty}1/K_n=\infty$. However, the latter condition excludes, for instance, $K_n=n\ln^2(n+1)$, for which ICPI still converges. To obtain the desired characterization, we further investigate the sets on which $V^{n-1}(t,x)\leq f(t,x)<V^n(t,x)$. In view of the monotonicity of the sequence $(V^n)_{n\geq0}$, these sets are pairwise disjoint. The key step is to estimate the contribution from those points at which $V^n(t,x)-f(t,x)$ is relatively large. To this end, we compare the conditional expectations of two consecutive value functions over a time interval of length proportional to $\ln(1+K_n)/K_n$, starting from the first time in this interval at which the above difference is at least a prescribed level and $V^{n-1}\leq f$. Integrating the resulting estimate with respect to the right endpoint of the interval enables us to establish the sufficiency of \eqref{eq1}, see Lemma~\ref{lem:window} and Proposition~\ref{prop:block}.

To establish the necessity, we construct a running reward which is negative on an initial time interval, positive on a subsequent interval and sufficiently negative near the terminal time. Suppose that the updated policy prescribes the intensity $K_n$ over an interval of length $u$ on which the running reward is $-1$. The contribution from the value function at the end of this interval is then discounted by $e^{-K_nu}$, whereas the expected running loss over the interval is $(1-e^{-K_nu})/K_n$. Comparing these two terms, we show that whenever $\sum_{n=1}^{\infty}\ln(1+K_n)/K_n<\infty$, the value functions may remain nonpositive on a common initial time interval even though the optimal value function is strictly positive at time zero. As a consequence, for $K_n=cn^p$ with $c,p>0$, ICPI converges for all problems under consideration if and only if $p\leq1$. For $K_n=cn\ln^q(n+1)$ with $c>0$ and $q\geq0$, the corresponding condition is $q\leq2$.

Secondly, we derive the convergence rate of ICPI by estimating the difference between $V$ and $V^n$ under an exponentially weighted supremum norm. In particular, when $K_n=cn$, we obtain the uniform convergence rate of order $1/n$, which is shown to be sharp in Example~\ref{ex:lower}. We further derive convergence rates for $K_n=cn\ln^q(n+1)$ with $0<q\leq2$, see Proposition~\ref{prop:logrates}. As a byproduct of our convergence analysis, we show that the stopping times induced by the value functions $V^n$ increase almost surely to the first contact time of $V$ with $f$, capped at $T$, see Corollary~\ref{cor:stop}.

Finally, under the additional uniform ellipticity condition, we study the convergence of the derivatives of $V^n$ when $K_n$ tends to infinity with uniformly bounded increments. A technical difficulty stems from the fact that the coefficient $a^n$ in the linear equation for $V^n$ can be as large as $K_n$. By taking advantage of the preceding convergence rate and the particular form of the policy improvement in \eqref{eq:PI}, we show that the product $a^n(f-V^n)$ is uniformly bounded in $n$. Building upon this estimate, we first establish the strong convergence of $V^n$ to $V$ under the local $W^{1,2}_p$ norm for each $1<p<\infty$. We then make use of the common terminal condition of the value functions to derive the uniform convergence rate of their first order spatial derivatives on $[0,T)\times\R^d$. For $K_n=cn$, the convergence rate is of order $1/\sqrt n$, which is also sharp, see Example~\ref{ex:grad}.

The rest of the paper is organized as follows. Section~\ref{sec:model} presents the model, the ICPI and our main results. Section~\ref{sec:eval} establishes the policy improvement property and some preliminary estimates. Section~\ref{sec:window} is devoted to the proof of Theorem~\ref{thm:main}. In Section~\ref{sec:fixed}, we study the convergence of ICPI with multiple iterations at each cap.  Section~\ref{sec:rates} establishes the convergence rates of the value functions and the convergence of the induced stopping times. In Section~\ref{sec:grad}, we provide the convergence analysis of the derivatives of the value functions. 

\subsection{Notations}

Let $\N$ be the set of all positive integers. Throughout the paper, we fix $d,m\in\N$ and a finite time horizon $T>0$, and write $\T:=[0,T]$. We adopt the convention $\inf\emptyset=\infty$. For any $x\in\R^d$ and $r>0$, let $B_r(x)$ be the open ball centered at $x$ with radius $r$. We use $|\cdot|$ to denote the Euclidean norm of a vector or the Frobenius norm of a matrix.

Given a function $w(t,x):\T\times\R^d\to\R$, we denote by $\partial_t w$ its first order partial derivative with respect to $t$, and by $D_xw$ and $D_x^2w$ its gradient and Hessian matrix with respect to $x$, respectively. At $t=0$ and $t=T$, the time derivatives are understood as the right and left derivatives, respectively. We denote by $\Cc_b^{1,2}(\T\times\R^d)$ the space of all bounded continuous functions $w$ such that $\partial_t w$, $D_xw$ and $D_x^2w$ are bounded and continuous on $\T\times\R^d$. For any $\beta>0$, we define 
$$
\|w\|_\infty:=\sup_{(t,x)\in\T\times\R^d}|w(t,x)|,\quad
\|w\|_\beta:=\sup_{(t,x)\in\T\times\R^d}e^{-\beta(T-t)}|w(t,x)|.
$$
It follows immediately that $e^{-\beta T}\|w\|_\infty\leq\|w\|_\beta\leq\|w\|_\infty$. For a function $w$ defined on $\R^d$, we write $\|w\|_\infty:=\sup_{x\in\R^d}|w(x)|$. 

For an open cylinder $Q\subset\R\times\R^d$ and $1<p<\infty$, we further introduce the Sobolev norm
$$
\|w\|_{W^{1,2}_p(Q)}:=\|w\|_{L^p(Q)}+\|\partial_t w\|_{L^p(Q)}
+\|D_xw\|_{L^p(Q)}+\|D_x^2w\|_{L^p(Q)},
$$
where the derivatives are understood in the distributional sense. We denote by $W^{1,2}_p(Q)$ the space of all functions with finite norm $\|\cdot\|_{W^{1,2}_p(Q)}$.

\section{Model Setup and Main Results}\label{sec:model}

We consider an optimal stopping problem over the finite time horizon $\T$. Let $W=(W_s)_{s\in\T}$ be an $m$-dimensional standard Brownian motion on a probability space $(\Omega,\Fc,\P)$ and let $\F=(\Fc_s)_{s\in\T}$ be the natural filtration generated by $W$ with the usual augmentation. The state process $X$ satisfies the following SDE:
\be\label{eq:sde}
	dX_s=b(s,X_s) ds+\sigma(s,X_s) dW_s,
\ee
where $b:\T\times\R^d\to\R^d$ and $\sigma:\T\times\R^d\to\R^{d\times m}$ are the drift and diffusion coefficients, respectively. We denote by $\E_{t,x}$ the condition expectation under $X_t=x$. For each $t\in\T$, let $\mathcal T_{t,T}$ be the collection of all $\F$-stopping times taking values in $[t,T]$.

An agent aims to maximize the expected cumulative running reward up to the stopping time together with the reward received upon stopping. More precisely, the value function of the optimal stopping problem is defined by
\be\label{eq:value}
	V(t,x):=\sup_{\tau\in\mathcal T_{t,T}}\E_{t,x}\left[\int_t^\tau g(s,X_s) ds+
	f(\tau,X_\tau)\mathbf{1}_{\{\tau<T\}}+h(X_T)\mathbf{1}_{\{\tau=T\}}\right],
\ee
where $g$ denotes the running reward, $f$ denotes the reward for stopping prior to $T$, and $h$ denotes the terminal reward if the agent has not stopped before $T$.

\begin{Assumption}\label{ass:data}
	\bi
	\item[(i)] The functions $b$ and $\sigma$ are bounded and continuous on $\T\times\R^d$, and are Lipschitz continuous in $x$ uniformly in $t\in\T$.
	\item[(ii)] The functions $g:\T\times\R^d\to\R$ and $h:\R^d\to\R$ are bounded and uniformly continuous. Moreover, $f\in\Cc_b^{1,2}(\T\times\R^d)$ and $h(x)\geq f(T,x)$ for all $x\in\R^d$. And define \be\label{eq:constants}
	M_0:=T\|g\|_\infty+\max\{\|f\|_\infty,\|h\|_\infty\},\quad
	A_0:=\sup_{(t,x)\in\T\times\R^d}\max\{0,-\Lc f(t,x)-g(t,x)\}.
	\ee
	\ei
\end{Assumption}

In view of Assumption~\ref{ass:data} Part~(i), the SDE \eqref{eq:sde} admits a unique strong solution for any given $(t,x)\in\T\times\R^d$. We do not impose any nondegeneracy condition on $\sigma$ in the convergence analysis of the value functions. In particular, $\sigma$ can be identically zero.

For any $\varphi\in\Cc^{1,2}(\T\times\R^d)$, define
$$
\Lc\varphi(t,x):=\partial_t\varphi(t,x)+b(t,x)\cdot D_x\varphi(t,x)
+\frac12\tr\left(\sigma(t,x)\sigma^T(t,x)D_x^2\varphi(t,x)\right).
$$
It follows from \eqref{eq:value} and Assumption~\ref{ass:data} Part~(ii) that $V(t,x)\geq f(t,x)$ for all $(t,x)\in\T\times\R^d$ and $V(T,x)=h(x)$ for all $x\in\R^d$. The obstacle problem associated with \eqref{eq:value} is given by
\be\label{eq:vi}
	\min\{-\Lc V-g,V-f\}=0\quad\text{on }(0,T)\times\R^d,\quad V(T,\cdot)=h.
\ee
Clearly, $M_0$ is an upper bound for the absolute value of the payoff in \eqref{eq:value}, and $A_0$ is the smallest nonnegative constant such that $\Lc f+g\geq-A_0$. As we shall see later, the latter inequality plays an important role in estimating the loss incurred by delaying the stopping decision.

\subsection{Increasing-cap policy iteration}

To introduce ICPI for \eqref{eq:value}, we first consider the randomized formulation of the optimal stopping problem. We call a bounded nonnegative Borel measurable function $a:\T\times\R^d\to[0,\infty)$ an admissible policy. The value function under an admissible policy $a$ is defined by
\be\label{eq:policy}
	\begin{aligned}
		J^a(t,x):=\E_{t,x}\bigg[&
		\int_t^T e^{-\int_t^s a(r,X_r) dr}\big(g(s,X_s)+a(s,X_s)f(s,X_s)\big) ds
		+e^{-\int_t^T a(r,X_r) dr}h(X_T)\bigg].
	\end{aligned}
\ee
Under the policy $a$, the agent stops at intensity $a(s,X_s)$ prior to $T$ and receives $h(X_T)$ if no stopping occurs before $T$. Lemma~\ref{lem:eval} justifies the representation in \eqref{eq:policy}.

We prescribe a deterministic sequence of intensity caps $(K_n)_{n\geq0}$ satisfying
\be\label{eq:caps}
	K_0=0,\quad 0<K_1\leq K_2\leq\cdots\leq  K_n<\infty,\quad\forall n\in\N.
\ee
\noindent\begin{minipage}{\linewidth}
	\smallskip
	\textbf{Increasing-cap policy iteration (ICPI) for optimal stopping}
	\par\smallskip\hrule\medskip
	\textbf{Initialization:} Set $a^0\equiv0$ and $V^0:=J^0$, corresponding to waiting until $T$.
	\par\smallskip
	\textbf{Iteration:} For $n=1,2,\ldots$, given $V^{n-1}$, carry out the following two steps.
	\vskip -5pt
	\be\label{eq:PI}
		\begin{aligned}
			&\text{\textbf{1.} Policy improvement.}
			&&a^n(t,x):=K_n\mathbf{1}_{\{f(t,x)\geq V^{n-1}(t,x)\}},\quad (t,x)\in\T\times\R^d.	\\	
			&\text{\textbf{2.} Policy evaluation.}
			&&V^n(t,x):=J^{a^n}(t,x)\quad\text{for $(t,x)\in \T\times \R^d$.}
		\end{aligned}
	\ee
	\vskip -5pt
	\par\smallskip\hrule\medskip
\end{minipage}

\begin{Remark}
At each iteration, ICPI performs one policy improvement and one policy evaluation. If $K_{n+1}=K_n$, we update the policy again under the same cap. If $K_{n+1}>K_n$, we use $V^n$ directly to improve the policy over the larger interval $[0,K_{n+1}]$. Corollary~\ref{cor:repeat} describes how the number of iterations at each cap affects convergence.
\end{Remark}

\subsection{Main results}

Our first main result characterizes the sequences of intensity caps for which the value functions generated by ICPI converge uniformly to the optimal stopping value under Assumption~\ref{ass:data}.

\begin{Theorem}\label{thm:main}
	Let Assumption~\ref{ass:data} and \eqref{eq:caps} hold. Then the ICPI is well-defined, each $V^n$ is a bounded Borel measurable function, and $V^0\leq V^1\leq\cdots\leq V$. Moreover, for any fixed $T>0$, the following two statements are equivalent.
	\bi
	\item[(i)] For every choice of $b, \sigma, f, g, h$ satisfying Assumption \ref{ass:data}, we have $\lim_{n\to\infty}\|V^n-V\|_\infty=0$.
	\item[(ii)] The sequence $(K_n)_{n\in\N}$ satisfies
	\be\label{eq:criterion}
	\lim_{n\to\infty}K_n=\infty,\quad \sum_{n=1}^\infty\frac{\ln(1+K_n)}{K_n}=\infty.
	\ee
	\ei
\end{Theorem}
As shown in Example~\ref{ex:lower} and Proposition~\ref{prop:fail}, if \eqref{eq:criterion} fails, one can choose a smooth bounded running reward $g$ depending only on time and take $f=h=0$ so that the ICPI values fail to converge to $V$ even at time zero.

Our second main result concerns the convergence rates of the value functions generated by ICPI and of their spatial derivatives.

\begin{Theorem}\label{thm:rates}
	Let Assumption~\ref{ass:data} and \eqref{eq:caps} hold. Suppose that $\lim_{n\to\infty}K_n=\infty$ and there exists a constant $\beta>0$ such that $K_n-K_{n-1}\leq\beta$ for all $n\in\N$. Then the following assertions hold.
	\bi
	\item[(i)] For any $(t,x)\in\T\times\R^d$, we have
	\be\label{eq:rate}
		0\leq V(t,x)-V^n(t,x)\leq\frac{A_0e^{\beta(T-t)}}{K_n+\beta},\quad \forall n\geq0.
	\ee
	In particular, if $K_n=cn$ for some $c>0$, we have
	\be\label{eq:linear}
		0\leq V(t,x)-V^n(t,x)\leq\frac{A_0e^{c(T-t)}}{c(n+1)},\quad \forall n\geq0.
	\ee

	\item[(ii)] Suppose in addition that there exists a constant $\lambda>0$ such that
	\be\label{eq:ell}
		\xi^T\sigma(t,x)\sigma^T(t,x)\xi\geq\lambda|\xi|^2,\quad \forall (t,x)\in\T\times\R^d,\ \xi\in\R^d.
	\ee
	Then $D_xV^n$ and $D_xV$ are continuous on $[0,T)\times\R^d$. For any cylinder $Q\Subset(0,T)\times\R^d$ and any $1<p<\infty$, we have
	\be\label{eq:strong}
		\sup_{n\geq0}\|V^n\|_{W^{1,2}_p(Q)}+\|V\|_{W^{1,2}_p(Q)}<\infty,\quad
		\lim_{n\to\infty}\|V^n-V\|_{W^{1,2}_p(Q)}=0.
	\ee
	Moreover, there exists a constant $C>0$ independent of $n$ such that
	\be\label{eq:gradient}
		\sup_{(t,x)\in[0,T)\times\R^d}|D_xV^n(t,x)-D_xV(t,x)|\leq\frac{C}{\sqrt{K_n+\beta}},\quad\forall n\in\N.
	\ee
	\ei
	For $K_n=cn$ with $c>0$, the convergence rates in \eqref{eq:linear} and \eqref{eq:gradient} are sharp even if the estimates are restricted to a fixed compact subset of $[0,T)\times\R^d$.
\end{Theorem}

\begin{Remark}
	As can be seen from the proof of Theorem~\ref{thm:rates} Part~(i), the estimate \eqref{eq:rate} still holds without requiring $\lim_{n\to\infty}K_n=\infty$. It is also worth noting that, under Assumption~\ref{ass:data} Part~(ii), the terminal reward $h$ is only assumed to be bounded and uniformly continuous. Hence, neither $D_xV^n$ nor $D_xV$ is necessarily bounded as $t$ approaches $T$. To derive the uniform estimate \eqref{eq:gradient}, we take advantage of the fact that the value functions under all policies have the same terminal condition.
\end{Remark}

\section{Policy Evaluation and Policy Improvement}\label{sec:eval}

In this section, we establish the policy improvement property of ICPI. As the stopping intensity $a^n$ is in general only Borel measurable,
it is not clear a priori whether one can apply It\^o's formula to the corresponding
value function $V^n$. To this end, we shall first derive a probabilistic representation
of $J^a$ under the discount rate induced by an arbitrary policy $\ell$, which enables
us to compare the value functions under two different policies without imposing any
additional regularity conditions on $J^a$.

\begin{Lemma}\label{lem:eval}
	For any admissible policy $a$, $J^a$ is Borel measurable, $|J^a|\leq M_0$
	and $J^a\leq V$. Fix $(t,x)\in\T\times\R^d$ and write
	$D_s^a:=\exp\big(-\int_t^s a(r,X_r)\,dr\big)$ for $t\leq s\leq T$.
	The process $J^a(s,X_s)$ admits a continuous adapted version $Y$ such that
	$Y_\tau=J^a(\tau,X_\tau)$ a.s. for each $\tau\in\mathcal T_{t,T}$.
	For any admissible policy $\ell$ and $\tau\in\mathcal T_{t,T}$,
	\be\label{eq:other}
	J^a(t,x)=\E_{t,x}\!\left[D_\tau^\ell J^a(\tau,X_\tau)
	+\int_t^\tau D_s^\ell\big(g+af+(\ell-a)J^a\big)(s,X_s)\,ds\right].
	\ee
	In particular,
	\be\label{eq:diff}
	J^\ell(t,x)-J^a(t,x)=\E_{t,x}\!\left[\int_t^T D_s^\ell
	(\ell-a)(s,X_s)\big(f(s,X_s)-J^a(s,X_s)\big)\,ds\right].
	\ee
\end{Lemma}

\begin{proof}
	Let $X^{t,x}$ solve \eqref{eq:sde} and set $X_s^{t,x}=x$ for $s<t$. We first obtain from Assumption~\ref{ass:data} Part~(i), the $L^2$ maximal inequality and Gronwall's inequality that
	\be\label{eq:start}
	\E\!\left[\sup_{0\leq s\leq T}|X_s^{t,x}-X_s^{t',x'}|^2\right]
	\leq C\big(|x-x'|^2+|t-t'|\big).
	\ee
	Thus the path laws form a weakly continuous probability kernel in $(t,x)$.
	Since the payoff in \eqref{eq:policy} is jointly Borel in $t$ and the path,
	$J^a$ is Borel measurable.

	For $t<T$, set $F_s=1-D_s^a$ for $t\leq s<T$ and $F_T=1$. Then
	$dF_s=D_s^a a(s,X_s)\,ds$ on $[t,T)$ and $F_T-F_{T-}=D_T^a$.
	Moreover, by Fubini's theorem,
	$$
	\int_t^T D_r^a g(r,X_r)dr=\int_t^T g(r,X_r)\left(\int_{r}^TdF_s\right)dr=\int_{t}^T\left(\int_t^s g(r,X_r)dr\right)dF_s.
	$$
	Then, by \eqref{eq:policy} and \cite[Theorem~2.1]{GS},
	$$
	J^a(t,x)=\E_{t,x}\!\left[\int_{t}^T\left(\int_t^sg(r,X_r)dr+f(s,X_s)\mathbf{1}_{\{s<T\}}+h(X_T)\mathbf{1}_{\{s=T\}}\right)dF_s\right]\leq V(t,x).
	$$
Since the integrand is bounded in absolute
	value by $M_0$ and $\int_t^T dF_s=1$, we also have $|J^a|\leq M_0$.
	For $t=T$, both assertions follow from $J^a(T,x)=V(T,x)=h(x)$.
	
	Let $M_s^a$ be the conditional expectation given $\Fc_s$ of the random
	variable in \eqref{eq:policy}. This bounded martingale has a continuous
	version in the Brownian filtration. Define
	\[
	Y_s:=\frac{1}{D_s^a}\left(M_s^a-\int_t^s D_r^a(g+af)(r,X_r)\,dr\right).
	\]
	Then $Y$ is continuous and adapted. For each $\tau\in\mathcal T_{t,T}$,
	the strong Markov property of $(s,X_s)$ gives
	\[
	M_\tau^a=\int_t^\tau D_s^a(g+af)(s,X_s)\,ds
	+D_\tau^a J^a(\tau,X_\tau),\qquad
	Y_\tau=J^a(\tau,X_\tau)\quad\text{a.s.}
	\]
	By the product rule,
	\be\label{eq:sm}
	d(D_s^\ell Y_s)
	=-D_s^\ell\big[(g+af)(s,X_s)+(\ell-a)(s,X_s)Y_s\big]ds+\frac{D_s^\ell}{D_s^a} dM_s^a.
	\ee
	Since $D_s^\ell/D_s^a\leq e^{T\|a\|_\infty}$, the second term on the right-hand side above is a square-integrable martingale. Integrating \eqref{eq:sm} from $t$ to $\tau$
	and taking expectations gives \eqref{eq:other}. Then subtracting \eqref{eq:other}
	at $\tau=T$ from \eqref{eq:policy} for $\ell$ gives \eqref{eq:diff}.
\end{proof}

We now show that the value functions generated by ICPI
are nondecreasing in $n$. In addition, we derive an estimate on the difference
between $V^n$ and the stopping reward $f$, which will play an important role
in the subsequent convergence analysis.

\begin{Lemma}\label{lem:one}
The ICPI iterates in \eqref{eq:PI} are well defined and
$V^{n-1}\leq V^n\leq V$ for all $n\geq1$. Moreover, for any $(t,x)\in\T\times\R^d$ and
$\tau\in\mathcal T_{t,T}$, we have
\be\label{eq:one}
\begin{aligned}
 V^n(t,x)\geq \E_{t,x}\bigg[&e^{-K_n(\tau-t)}V^n(\tau,X_\tau)+\int_t^\tau e^{-K_n(s-t)}
 \big(g(s,X_s)+K_n\max\{f(s,X_s),V^{n-1}(s,X_s)\}\big) ds\bigg].
\end{aligned}
\ee
In particular,
\be\label{eq:obstacle}
\begin{aligned}
 V^n(t,x)-f(t,x)
 &\geq \E_{t,x}\bigg[e^{-K_n(T-t)}\big(h(X_T)-f(T,X_T)\big)+\int_t^T e^{-K_n(s-t)}(\Lc f+g)(s,X_s) ds\bigg]\\
 &\geq -\frac{A_0}{K_n}\big(1-e^{-K_n(T-t)}\big),\quad \forall (t,x)\in \T\times\R^d.
\end{aligned}
\ee
\end{Lemma}
\begin{proof}
Starting with $a^0=0$, we deduce inductively from Lemma~\ref{lem:eval} that both $a^n$ and $V^n$ are Borel measurable. Note that
$0\leq a^{n-1}\leq K_{n-1}\leq K_n$. Hence, by the choice of $a^n$ in
\eqref{eq:PI}, we have $(a^n-a^{n-1})(f-V^{n-1})\geq0$ over $\T\times\R^d$. Taking $\ell=a^n$
and $a=a^{n-1}$ in \eqref{eq:diff} then yields $V^n\geq V^{n-1}$, while $V^n\leq V$
follows directly from Lemma~\ref{lem:eval}.

In view of the monotonicity of $V^n$ and the fact that $K_n-a^n\geq0$, it
follows from \eqref{eq:PI} that
$$
 a^n f+(K_n-a^n)V^n
 \geq a^n f+(K_n-a^n)V^{n-1}
 =K_n\max\{f,V^{n-1}\}.
$$
This, together with \eqref{eq:other} applied to $a=a^n$ and $\ell\equiv K_n$,
gives \eqref{eq:one}. Then by taking
$\tau=T$ in \eqref{eq:one} and using the fact that
$\max\{f(s,X_s),V^{n-1}(s,X_s)\}\geq f(s,X_s)$, we get
$$
 V^n(t,x)\geq \E_{t,x}\bigg[e^{-K_n(T-t)}h(X_T)+\int_t^T e^{-K_n(s-t)}
\big(g(s,X_s)+K_nf(s,X_s)\big) ds\bigg].
$$ 
Also, applying It\^o's formula to $e^{-K_n(s-t)}f(s,X_s)$ and using the boundedness of
$D_x f$ and $\sigma$ yields
$$
 f(t,x)=\E_{t,x}\!\left[e^{-K_n(T-t)}f(T,X_T)+
 \int_t^T e^{-K_n(s-t)}\big(K_n f(s,X_s)-\Lc f(s,X_s)\big) ds\right].
$$
Taking the difference of the two estimates gives
$$
\begin{aligned}
	V^n(t,x)-f(t,x)
	&\geq \E_{t,x}\bigg[e^{-K_n(T-t)}\big(h(X_T)-f(T,X_T)\big)+\int_t^T e^{-K_n(s-t)}(\Lc f+g)(s,X_s) ds\bigg]\\
	&\geq -\frac{A_0}{K_n}\big(1-e^{-K_n(T-t)}\big),\quad \forall (t,x)\in \T\times\R^d,
\end{aligned}
$$
where the second line follows from $h\geq f(T,\cdot)$ and
\eqref{eq:constants}.
\end{proof}

To see how the estimate in \eqref{eq:obstacle} is related to the convergence
of ICPI, let us take $a=a^n$ and $\ell=0$ in \eqref{eq:other}.
For any $\tau\in\mathcal T_{t,T}$, a direct calculation gives
\be\label{eq:loss}
\begin{aligned}
 &\E_{t,x}\!\left[\int_t^\tau g(s,X_s) ds+
 f(\tau,X_\tau)\mathbf{1}_{\{\tau<T\}}+h(X_T)\mathbf{1}_{\{\tau=T\}}\right]-V^n(t,x)\\
 &=\E_{t,x}\!\left[(f(\tau,X_\tau)-V^n(\tau,X_\tau))\mathbf{1}_{\{\tau<T\}}
 +\int_t^\tau a^n(s,X_s)(V^n(s,X_s)-f(s,X_s)) ds\right].
\end{aligned}
\ee
By \eqref{eq:obstacle}, the first term on the right-hand side of \eqref{eq:loss}
is bounded above by $A_0/K_n$. It is worth noting that, although $a^n$ is
chosen according to the sign of $f-V^{n-1}$, the value function appearing
in the integral in \eqref{eq:loss} is $V^n$. In particular, the integrand
is positive precisely on the set where $V^{n-1}\leq f<V^n$. It thus remains
to estimate the contribution from this set as $K_n$ increases.

\section{Proof of Theorem \ref{thm:main}}\label{sec:window}

\subsection{Preliminary estimates}

We first show how the policy improvement property of ICPI leads to a sufficient condition for
$\|V^n-V\|_\infty\to 0$. Indeed, as $a^n>0$ implies $V^{n-1}\leq f$, we deduce from
Lemma~\ref{lem:one} that
$$
 a^n(V^n-f)\leq K_n(V^n-V^{n-1}).
$$
For any $\tau\in\mathcal T_{t,T}$, we first deduce from \eqref{eq:loss} and \eqref{eq:obstacle} that
\be 
\begin{aligned}
	&\E_{t,x}\!\left[\int_t^\tau g(s,X_s) ds+
	f(\tau,X_\tau)\mathbf{1}_{\{\tau<T\}}+h(X_T)\mathbf{1}_{\{\tau=T\}}\right]-V^n(t,x)\\
	&\leq \frac{A_0}{K_n}+ \E_{t,x}\!\left[\int_t^\tau a^n(s,X_s)\left[V^n(s,X_s)-f(s,X_s)\right] ds\right]. \label{eq:est1}
\end{aligned}
\ee 
The integrand on the right-hand side of \eqref{eq:est1} may take negative values. By the preceding inequality, it is bounded above by $K_n(V^n(s,X_s)-V^{n-1}(s,X_s))$,
which is nonnegative. We can thus integrate this upper bound up to $T$.
Taking the supremum over $\tau\in\mathcal T_{t,T}$, dividing by $K_n$ and summing over
$n=1,\ldots,N$, we obtain, by the monotonicity of $V^n$,
\be\label{eq:recip}
\begin{aligned}
 (V-V^N)(t,x)\sum_{n=1}^N\frac1{K_n}
 &\leq A_0\sum_{n=1}^N\frac1{K_n^2}
     +\E_{t,x}\left[\int_t^T (V^N(s,X_s)-V^0(s,X_s)) ds\right]\\
 &\leq A_0\sum_{n=1}^N\frac1{K_n^2}+2TM_0 .
\end{aligned}
\ee
Suppose that $K_n\to\infty$ and $\sum_{n=1}^\infty K_n^{-1}=\infty$. By the Stolz--Ces\`aro theorem, we have
$$
\lim_{N\to\infty}\frac{\sum_{n=1}^N K_n^{-2}}{\sum_{n=1}^N K_n^{-1}}=\lim_{N\to\infty}\frac{1}{K_N}=0.
$$
It thus follows from \eqref{eq:recip} that $V^N$ converges to $V$
uniformly on $\T\times\R^d$. For $K_n\to\infty$, the requirement that $\sum_{n=1}^\infty K_n^{-1}=\infty$ is stronger than the series condition in \eqref{eq:criterion}. For instance, if $K_n=n\ln^2(n+1)$, the series $\sum_{n=1}^\infty 1/K_n$ converges, whereas \eqref{eq:criterion} holds.

To establish the sufficiency of \eqref{eq:criterion}, we shall make further
use of the particular form of the policy improvement in \eqref{eq:PI}. To
this end, for each $n\geq1$, let
$$
 C_n=\{(s,y)\in\T\times\R^d: V^{n-1}(s,y)\leq f(s,y)<V^n(s,y)\},\quad n\geq1.
$$
A key observation is that the sets $C_n$ are pairwise disjoint. Indeed, once
$V^n(s,y)>f(s,y)$, we have $V^i(s,y)>f(s,y)$ for all $i\geq n$ by
Lemma~\ref{lem:one}. This also covers the case $V^{n-1}(s,y)=f(s,y)$.
By \eqref{eq:PI}, the integrand in \eqref{eq:est1} is positive precisely when $(s,X_s)\in C_n$. Keeping only this positive contribution, extending the resulting integral to $T$ and taking the supremum over $\tau\in\mathcal T_{t,T}$, we obtain
\be\label{eq:cross}
 0\leq (V-V^n)(t,x)
 \leq \frac{A_0}{K_n}+\E_{t,x}\left[\int_t^T
 K_n\left[V^n(s,X_s)-f(s,X_s)\right]\mathbf{1}_{\{(s,X_s)\in C_n\}} ds\right] .
\ee
For $(s,X_s)\in C_n$, we shall consider separately the cases where
$V^n(s,X_s)-f(s,X_s)$ is small and where this difference is relatively
large. In the former case, the disjointness of the sets $C_n$ allows us to
sum the corresponding terms in \eqref{eq:cross}. In the latter case, we
shall relate the integral over a short time interval to the improvement
of the value function at the right endpoint of the interval.

\subsection{Sufficiency of the convergence condition}

Fix an arbitrary $\theta\in(0,1)$. For each $n\geq1$, we choose the length
of the time interval and the level of $V^n-f$ as
\be\label{eq:threshold}
 \delta_n=\theta\frac{\ln(1+K_n)}{K_n},\quad
 H_n=3\|\Lc f+g\|_\infty \delta_n e^{K_n\delta_n}.
\ee
With this choice of $\delta_n$ and $H_n$, we have
\be\label{eq:decay}
 \delta_n K_n H_n
 =3\|\Lc f+g\|_\infty \theta^2
 \frac{[\ln(1+K_n)]^2(1+K_n)^\theta}{K_n}\to0
 \quad\text{if }K_n\to\infty .
\ee
Note also that the expression on the right-hand side of \eqref{eq:decay}
tends to zero as $K_n$ tends to zero, and hence is bounded uniformly over
all $K_n>0$. The following lemma provides the desired estimate on the part
of $C_n$ where $V^n-f\geq H_n$.

\begin{Lemma}\label{lem:window}
For each $n\geq 0$, set $I_n:= \{ (s,x)\in C_n: V^n(s,x)-f(s,x) \geq H_n\}$. Then for any $t\leq l\leq r\leq T$ satisfying $r-l\leq\delta_n$, we have
\begin{align}
	&\E_{t,x}\left[\int_l^r K_n(V^n(s,X_s)-f(s,X_s))
	\mathbf{1}_{\{(s,X_s)\in I_n\}} ds\right]\leq \E_{t,x}\big[V^n(r,X_r)-V^{n-1}(r,X_r)\big],
	\label{eq:short}\\
	&\delta_n\E_{t,x}\left[\int_t^T K_n(V^n(s,X_s)-f(s,X_s))
	\mathbf{1}_{\{(s,X_s)\in I_n\}} ds\right]\leq \E_{t,x}\left[\int_t^T\big(V^n(s,X_s)-V^{n-1}(s,X_s)\big) ds\right].
	\label{eq:large}
\end{align}
\end{Lemma}

\begin{proof}
	{\bf Step 1.} \emph{Bounds for the two policy terms.}
	Fix $(t,x)\in\T\times\R^d$, $n\geq1$ and $t\leq l\leq r\leq T$ with
	$r-l\leq\delta_n$. For $i=n-1,n$, write
	\[
	Y_s^i:=V^i(s,X_s)-f(s,X_s),\qquad a_s^i:=a^i(s,X_s),\qquad t\leq s\leq T.
	\]
	Subtracting It\^o's formula for $f(s,X_s)$ from \eqref{eq:sm} with $a=a^i$ gives
	\be\label{eq:drift}
	\begin{aligned}
		dY_s^i&=\big[a_s^iY_s^i-(\Lc f+g)(s,X_s)\big]\,ds+dN_s^i,\\
		dN_s^i&=e^{\int_t^s a_u^i du}\,dM_s^{a^i}
		-D_xf(s,X_s)^\top\sigma(s,X_s)\,dW_s.
	\end{aligned}
	\ee
	Here $M^{a^i}$ is the bounded martingale in \eqref{eq:sm}, 
	and $N^i$ is a square-integrable martingale. Notice that the right-hand side of \eqref{eq:short} is $\E_{t,x}[Y_r^n-Y_r^{n-1}]$. By \eqref{eq:drift},
	\[
	d(Y_s^n-Y_s^{n-1})
	=\big[a_s^nY_s^n-a_s^{n-1}Y_s^{n-1}\big]\,ds+d(N_s^n-N_s^{n-1}).
	\]
	To bound the drift from below, we need an upper bound for $a^{n-1}(V^{n-1}-f)$
	and a lower bound for $a^n(V^n-f)$. 
	For $i\geq1$, \eqref{eq:PI} and Lemma~\ref{lem:one} give
	\be\label{eq:previous}
	\begin{aligned}
		(K_i-a^i)(V^i-f)=K_i\mathbf{1}_{\{V^{i-1}>f\}}(V^i-f)\geq K_i\mathbf{1}_{\{V^{i-1}>f\}}(V^{i-1}-f)\geq0.
	\end{aligned}
	\ee
	In particular, $a^{n-1}(V^{n-1}-f)\leq K_{n-1}(V^{n-1}-f)$.
	This also holds for $n=1$ since $a^0=K_0=0$. For the lower bound, we split the set where $a^n=K_n$ according to the sign of $V^n-f$. On $\{V^n\leq f\}$,
	$$
	\{V^{n-1}\leq f\} =\{V^n\leq f\}\,\dot\cup\,\{V^{n-1}\leq f<V^n\}=\{V^n\leq f\}\,\dot\cup\, C_n .
	$$
	Then by \eqref{eq:obstacle}, $ K_n(f-V^n)\mathbf{1}_{\{V^n\leq f\}}\leq A_0.$
	Since $V^n-f>0$ on $C_n$ and $I_n\subset C_n$, we also have
	$
	K_n(V^n-f)\mathbf{1}_{C_n}\geq K_n(V^n-f)\mathbf{1}_{I_n}.
	$
	Then,
	\be\label{eq:current}
	\begin{aligned}
		a^n(V^n-f)
		&=K_n(V^n-f)\mathbf{1}_{\{V^{n-1}\leq f\}}=K_n(V^n-f)\mathbf{1}_{C_n}-K_n(f-V^n)\mathbf{1}_{\{V^n\leq f\}}\\
		&\geq K_n(V^n-f)\mathbf{1}_{I_n}-A_0.
	\end{aligned}
	\ee
	
	{\bf Step 2.} Now we prove \eqref{eq:short}. For $t\leq s\leq r$, take $Z_s:=Y_s^n-e^{K_{n-1}(r-s)}Y_s^{n-1}$, \eqref{eq:drift} gives
	\[
	\begin{aligned}
		dZ_s
		&=\Big[a_s^nY_s^n+e^{K_{n-1}(r-s)}\left( K_{n-1}-a_s^{n-1} \right)Y_s^{n-1}
		+\left( e^{K_{n-1}(r-s)}-1 \right)(\Lc f+g)(s,X_s)\Big]\,ds+dM_s,
	\end{aligned}
	\]
	where $dM_s=dN_s^n- e^{K_{n-1}(r-s)}dN_s^{n-1}$. Then \eqref{eq:previous} with $i=n-1$, \eqref{eq:current} and $\Lc f+g\geq-A_0$ together give that the drift term above is larger or equal to
	$$
	\begin{aligned}
		K_nY_s^n\mathbf{1}_{I_n}(s,X_s)-A_0-(e^{K_{n-1}(r-s)}-1)A_0=K_nY_s^n\mathbf{1}_{I_n}(s,X_s)-A_0e^{K_{n-1}(r-s)}.
	\end{aligned}
	$$
	Now take
	$
	\rho:=\inf\big\{s\in[l,r]:Y_s^{n-1}\leq0,\ Y_s^n\geq H_n\big\}\wedge r,
	$
	which is a stopping time by continuity and adaptedness.  For $l\leq s<\rho$, either $Y_s^{n-1}>0$ or $Y_s^n<H_n$. Thus, for $l\leq s<\rho$, 
	$
	\mathbf{1}_{I_n}(s,X_s)\leq\mathbf{1}_{\{Y_s^{n-1}\leq0,\,Y_s^n\geq H_n\}}=0,
	$
	which leads to
	$$
	\int_l^\rho K_nY_s^n\mathbf{1}_{I_n}(s,X_s)ds=0.
	$$
	On $\{\rho<r\}$, continuity gives $Y_\rho^{n-1}\leq0$ and $Y_\rho^n\geq H_n$.
	By $r-\rho\leq\delta_n$, $K_{n-1}\leq K_n$, $A_0\leq\|\Lc f+g\|_\infty$ and \eqref{eq:threshold},
	\[
	\begin{aligned}
		A_0\int_\rho^r e^{K_{n-1}(r-s)} ds
		& \leq A_0(r-\rho)e^{K_{n-1}(r-\rho)} \leq A_0\delta_n e^{K_n\delta_n}\\
		&\leq H_n\leq Y_\rho^n\leq Y_\rho^n-e^{K_{n-1}(r-\rho)} Y_\rho^{n-1}=Z_\rho.
	\end{aligned}
	\]
	On $\{\rho=r\}$, it is clear that
	$A_0\int_\rho^r e^{K_{n-1}(r-s)} ds=0\leq V^n(r,X_r)-V^{n-1}(r,X_r)=Z_\rho.$
	In sum, 
	\be\label{eq:weighted-bound0} 
	\int_l^\rho K_nY_s^n\mathbf{1}_{I_n}(s,X_s)\,ds=0
	\quad\text{and}\quad
	Z_\rho\geq A_0\int_\rho^r e^{K_{n-1}(r-s)}  ds.
	\ee 
	Since $M$ is a square-integrable martingale, we integrate from $\rho$ to $r$ to obtain
	\be\label{eq:weighted-bound}
	\E_{t,x}[Z_r\mid\Fc_\rho]
	\geq Z_\rho-A_0\int_\rho^r e^{K_{n-1}(r-s)} ds +\E_{t,x}\!\left[\left.\int_\rho^r K_nY_s^n\mathbf{1}_{I_n}(s,X_s)\,ds\,\right|\Fc_\rho\right].
	\ee
	Taking expectations in \eqref{eq:weighted-bound} and combining with \eqref{eq:weighted-bound0} gives
	$$
	\begin{aligned}
		\E_{t,x}\big[V^n(r,X_r)-V^{n-1}(r,X_r)\big]= \E_{t,x}Z_r\geq \E_{t,x}\int_\rho^r K_nY_s^n\mathbf{1}_{I_n}(s,X_s)ds=  \E_{t,x}\int_l^r K_nY_s^n\mathbf{1}_{I_n}(s,X_s)ds.
	\end{aligned}
	$$
	
	{\bf Step 3.} To establish \eqref{eq:large}, we take
	$l=\max\{t,y-\delta_n\}$ and $r=\min\{y,T\}$ in \eqref{eq:short} and
	integrate both sides with respect to $y$ over $[t,T+\delta_n]$.
	For every fixed $s\in[t,T]$, we have $s\in[l,r]$ if and only if
	$y\in[s,s+\delta_n]$. On the other hand, for $y>T$, the right-hand side
	of \eqref{eq:short} equals zero in view of $V^n(T,X_T)=V^{n-1}(T,X_T)=h(X_T)$. Then the Tonelli's theorem yields \eqref{eq:large}.
\end{proof}

With the aid of Lemma~\ref{lem:window}, we can now bound the ICPI error in terms of the improvement in the value function over any given number of consecutive iterations.

\begin{Proposition}\label{prop:block}
For any integers $0\leq m<N$ and $\theta\in(0,1)$, the following estimate holds,
\be\label{eq:block}
\begin{aligned}
 &(V-V^N)(t,x)\sum_{n=m+1}^N\delta_n\\
 &\quad\leq A_0\sum_{n=m+1}^N\frac{\delta_n}{K_n}
  +\E_{t,x}\left[\int_t^T\big(V^N(s,X_s)-V^m(s,X_s)\big) ds\right]
  +(T-t)\max_{m<n\leq N}\delta_n K_n H_n .
\end{aligned}
\ee
\end{Proposition}
\begin{proof}
	Multiplying both sides of \eqref{eq:cross} by $\delta_n$ and summing over
	$n=m+1,\ldots,N$, we see from the monotonicity of $V^n$ that
	\be\label{eq:thm.sufficient} 
	\begin{aligned}
		&(V-V^N)(t,x)\sum_{n=m+1}^N\delta_n\\
		&\quad\leq A_0\sum_{n=m+1}^N\frac{\delta_n}{K_n}
		+\sum_{n=m+1}^N\delta_n\E_{t,x}\int_t^T
		K_n\left[V^n(s,X_s)-f(s,X_s)\right]\mathbf{1}_{\{(s,X_s)\in C_n\}} ds .
	\end{aligned}
	\ee 
	Then we split $C_n$ into $I_n$ and $C_n \setminus I_n$. On $I_n$, applying \eqref{eq:large} and summing the differences of the two consecutive value functions yields the upper bound $\E_{t,x}\int_t^T (V^N(s,X_s)-V^m(s,X_s)) ds$. On $C_n\setminus I_n$, the corresponding integrand, after multiplication by $\delta_n$, is bounded by $\delta_n K_n H_n\mathbf{1}_{\{(s,X_s)\in C_n\}}$. 
	As the sets $C_n$ are pairwise
	disjoint, at most one of these indicators is nonzero for each $(s,X_s)$.
	Hence, the sum of these integrands is bounded above by
	$\max_{m<n\leq N}\delta_n K_n H_n$. Integrating over $[t,T]$ gives the
	last term in \eqref{eq:block} and completes the proof.
\end{proof}

\begin{proof}[{\bf Proof of sufficiency in Theorem~\ref{thm:main}}]
	Taking $m=0$ in \eqref{eq:block}, we deduce from Lemma~\ref{lem:eval} that
	$$
	(V-V^N)(t,x)\sum_{n=1}^N\delta_n\leq A_0\sum_{n=1}^N\frac{\delta_n}{K_n}+ 2TM_0+T\sup_{n\geq1}\delta_n K_n H_n,\quad \forall N \text{ and } \forall (t,x)\in \T\times\R^d.
	$$
	By \eqref{eq:decay}, the sum of the last two terms on the right-hand side is finite uniformly over $N$ and $(t,x)$. Meanwhile, by \eqref{eq:criterion} and \eqref{eq:threshold},
	we have $\sum_{n=1}^N\delta_n\to\infty$ as $N\to\infty$. By the same
	argument following \eqref{eq:recip} using Stolz--Ces\`aro theorem, with weights $\delta_n$ in place of
	$1/K_n$, we obtain 
	$\left( \sum_{n=1}^N\delta_n/K_n\right) /\left({\sum_{n=1}^N\delta_n}\right)\to0.$
	Dividing \eqref{eq:thm.sufficient} by $\sum_{n=1}^N\delta_n$ and sending $N\to\infty$ thus yields the desired uniform convergence. 
\end{proof}

\subsection{Necessity of the convergence condition}

We next turn to the necessity of \eqref{eq:criterion} in
Theorem~\ref{thm:main}. For this purpose, it suffices to consider the
special case where $f=h=0$ and the running reward $g$ depends only on time.
One may take $m=d$, $b=0$ and $\sigma=I_d$, although the choice of the
state dynamics does not affect the arguments below. Indeed, by induction
in \eqref{eq:PI}, both $a^n$ and $V^n$ are independent of $x$ for all $n$.
For ease of exposition, we suppress the state variable in these examples.

\begin{Example}\label{ex:lower}
Let $g(t)=-1$. Clearly, it is optimal to stop immediately, and hence
$V(t)=0$, whereas $V^0(t)=-(T-t)$. Suppose that $V^{n-1}\leq0$. It follows
from \eqref{eq:PI} that $a^n\equiv K_n$, and a direct calculation gives
\be\label{eq:lower}
 V(t)-V^n(t)=\int_t^T e^{-K_n(s-t)} ds
             =\frac{1-e^{-K_n(T-t)}}{K_n}.
\ee
In particular, $V^n\leq0$, and thus \eqref{eq:lower} holds for all $n\geq1$
by induction. If $(K_n)_{n\geq1}$ is bounded, it converges to a strictly
positive finite constant by monotonicity. Hence, for each $t<T$, the
right-hand side of \eqref{eq:lower} has a strictly positive limit. On the
other hand, if $K_n\to\infty$, then $V(t)-V^n(t)$ is asymptotically
equivalent to $1/K_n$ for any fixed $t<T$. This example also shows that
the order of convergence in \eqref{eq:rate} is sharp, in particular for
$K_n=cn$.
\end{Example}

In light of Example~\ref{ex:lower}, it remains to consider the case where
$K_n\to\infty$ but the series in \eqref{eq:criterion} converges. We shall
construct a running reward for which ICPI fails to converge
to the optimal stopping value even at the initial time.

\begin{Proposition}\label{prop:fail}
Suppose that $\sum_{n\geq1}\ln(1+K_n)/K_n<\infty$. Then, for any given
$T>0$, there exists a smooth bounded running reward $g$ on $[0,T]$ such
that $\lim_{n\to\infty}V^n(0)=0<V(0)$.
\end{Proposition}
\begin{proof}
Let $L=T/6$, and take two $C^\infty$ functions $0\leq\phi,\psi\leq1$ such
that $\phi=0$ outside $(L,3L)$, $\phi=1$ on $[5L/4,11L/4]$, $\psi=0$ on
$[0,3L]$ and $\psi=1$ on $[4L,6L]$. To construct such functions, one may
first extend $\exp(-1/(u(1-u)))$ on $(0,1)$ by zero outside $(0,1)$ and
normalize its integral to one. Integrating the resulting function from
$-\infty$ to $u$ gives a smooth transition from zero to one, which can be
rescaled and reflected on the corresponding intervals. We now define
$$
 g(t)=-1+2\phi(t)-M\psi(t)
$$
with the constant $M>0$ to be determined later. By choosing the deterministic
stopping time $11L/4$, we obtain $V(0)\geq-11L/4+2(11L/4-5L/4)=L/4$.
Meanwhile, as $g\leq1$ and $g$ can only be positive on $(L,3L)$, we have
$\int_0^T\max\{g(s),0\} ds\leq2L$. Hence, for any choice of $M>0$, the
value function under any policy is bounded above by $2L$ on $[0,T]$.

It follows from $\sum_{n\geq1}\ln(1+K_n)/K_n<\infty$ that
$K_n\to\infty$. For each $n\geq1$, let
$
 d_n=\frac{\ln(1+2LK_n)}{K_n}.
$
As $\ln(1+2LK_n)/\ln(1+K_n)\to1$, we can first choose $N$ sufficiently
large such that $\sum_{n>N}d_n<L/2$, and then choose $M>e^{K_NT}$. Note
that for each $t\in[0,L]$, the discount factor induced by $a^N$ is bounded
below by $e^{-K_N T}$ on $[t,T]$ as $a^N\leq K_N$. In view of $g\leq-M$ on
$[4L,6L]$ and the above upper bound on the integral of the positive part
of $g$, we obtain
$$
 V^N(t)\leq 2L-2LM e^{-K_NT}<0,\quad 0\leq t\leq L .
$$
Let $r_N=L$ and $r_n=r_{n-1}-d_n$ for all $n>N$. By the choice of $N$,
$r_n>L/2$ for all $n\geq N$. We claim that $V^n(t)\leq0$ for $t\in[0,r_n]$.
Indeed, the case $n=N$ has been verified above. Suppose that $V^{n-1}\leq0$
on $[0,r_{n-1}]$ for some $n>N$. By the definition of $a^n$ and the choice
of $g$, we have $a^n=K_n$ and $g=-1$ on this interval. Then, by
splitting the integral in \eqref{eq:policy} at $r_{n-1}$ and using the fact
that $V^n(r_{n-1})\leq2L$, we deduce that, for each $t\in[0,r_n]$,
\begin{align*}
 V^n(t)
 &= -\frac{1-e^{-K_n(r_{n-1}-t)}}{K_n}
      + e^{-K_n(r_{n-1}-t)}V^n(r_{n-1})\leq\frac{(1+2LK_n)e^{-K_n(r_{n-1}-t)}-1}{K_n}\leq0 .
\end{align*}
Here the last inequality follows from $r_{n-1}-t\geq d_n$. This establishes
the claim by induction and, in particular, $V^n(0)\leq0$ for all $n\geq N$.
On the other hand, \eqref{eq:obstacle} implies $V^n(0)\geq-A_0/K_n$.
Letting $n\to\infty$ yields $\lim_{n\to\infty}V^n(0)=0$, whereas
$V(0)\geq L/4>0$, which completes the proof.
\end{proof}

Example~\ref{ex:lower} and Proposition~\ref{prop:fail} together establish
the necessity of \eqref{eq:criterion} in Theorem~\ref{thm:main}. We stress
that the necessity is understood in the sense of convergence for every
problem satisfying the stated assumptions. For a particular choice of
the reward functions, ICPI may converge even if
\eqref{eq:criterion} fails. For instance, when $g\geq0$ and $f=h=0$, it
is already optimal to wait until $T$, irrespective of the sequence $(K_n)_{n\geq1}$.

As a direct consequence of Theorem~\ref{thm:main}, we obtain the following
characterization for several commonly used choices of $K_n$.

\begin{Corollary}\label{cor:classes}
Let $c>0$. For $K_n=cn^p$ with $p>0$ (resp. $K_n=cn\ln^q(n+1)$ with
$q\geq0$), the ICPI value functions converge uniformly to the optimal stopping
value for every admissible problem if and only if $p\leq1$ (resp. $q\leq2$).
For $K_n=cr^n$ with $r>1$, there exists a problem for which ICPI fails to converge to the optimal stopping value.
\end{Corollary}
\begin{proof}
For the above three choices of $K_n$, the sums in \eqref{eq:criterion} are asymptotically equivalent to $(p/c)(\ln n)/n^p$, $1/(cn(\ln n)^{q-1})$ and $(\ln r)n/(cr^n)$, respectively. The desired results then follow by applying the integral test in the first two cases and the ratio test in the last case.
\end{proof}

\section{ICPI with Multiple Iterations at Each Cap}\label{sec:fixed}

We perform $N_i$ policy iterations at each cap $\kappa_i$ before increasing it to $\kappa_{i+1}$. To see how $N_i$ affects the convergence, for a fixed $K>0$ we define $W_K(t,x):=\sup_{0\leq a\leq K}J^a(t,x)$, where the supremum is taken over Borel policies. For any such a policy $a$, we have the following error decomposition
\[
V-J^a=V-W_K+W_K-J^a.
\]
For any bounded Borel function $v$ on $\T\times\R^d$, define
$$
(\mathcal T_K v)(t,x):=\E_{t,x}\!\Big[e^{-K(T-t)}h(X_T)+\int_t^T e^{-K(s-t)}\big(g(s,X_s)+K\max\{f,v\}(s,X_s)\big)\,ds\Big].
$$

We first collect some standard results on the penalized problem and provide a quantitative estimate of the penalization error $V-W_K$. 

\begin{Lemma}\label{lem:penalty}
	For each $K>0$, $W_K$ is continuous and is the unique bounded Borel fixed point of
	$\mathcal T_K$, and 
	\be\label{eq:penstop}
	W_K(t,x)=\E_{t,x}\left[W_K(\tau,X_\tau)
	+\int_t^\tau\big(g(s,X_s)+K\max\{f(s,X_s)-W_K(s,X_s),0\}\big) ds\right],
	\ee
	$a_K^*:=K\mathbf{1}_{\{f\geq W_K\}}$ is an optimal policy. Moreover, $V$ is continuous and for any $\tau\in\mathcal T_{t,T}$, we have
	\be\label{eq:bias}
	0\leq V(t,x)-W_K(t,x)
	\leq\sup_{\substack{t\leq s\leq T, y\in\R^d}}
	\max\{f(s,y)-W_K(s,y),0\}
	\leq\frac{A_0}{K}\big(1-e^{-K(T-t)}\big).
	\ee
\end{Lemma}

\begin{proof}
	The fixed point characterization of $W_K$ and the optimality of $a_K^*$ follow from the Markov property
	and \cite[Theorem~2]{St12}, \cite[Proposition~4.1]{Liang}. The contraction property of $\mathcal T_K$ and \eqref{eq:start} show that $W_K$ is continuous, so is $V$ by the uniform convergence in \eqref{eq:bias}. Moreover, \eqref{eq:bias} follows by combining \cite[(35)]{St12} with \eqref{eq:obstacle} for $K_1=K$, while \eqref{eq:penstop} is an immediate consequence of \eqref{eq:other} with $a=a_K^*$ and $\ell=0$.	
\end{proof}

Now we analyze the error bound for iterations within a fix cap.

\begin{Proposition}\label{prop:repeat}
	Let $0\leq a^{K,0}\leq K$ be any Borel policy and set $U_0:=J^{a^{K,0}},$
	$a^{K,j+1}:=K\mathbf{1}_{\{f\geq U_j\}}$, and $U_{j+1}:=J^{a^{K,j+1}}$ for $j\geq 0$.
	Let $S_0=0$ and, for $j\geq1$, let $S_j$ be the $j$th arrival time of
	a Poisson process of rate $K$. Then $U_j\uparrow W_K$ uniformly on
	$\T\times\R^d$ and, for all $\beta>0$,
	\begin{align}
		& 0\leq W_K(t,x)-U_j(t,x)
		\leq 2M_0  \P(S_j\leq T-t)
		\leq 2M_0 e^{\beta(T-t)}\left(\frac{K}{K+\beta}\right)^j, \quad \forall j\geq0. \label{eq:repeat}\\
		&0\leq W_K(t,x)-U_j(t,x)
		\leq 2M_0\int_0^{K(T-t)}e^{-u}\frac{u^{j-1}}{(j-1)!}  du
		\leq 2M_0\frac{(K(T-t))^j}{j!},\quad \forall j\geq 1. \label{eq:factorial}
	\end{align}
\end{Proposition}
\begin{proof}
	Since $(a^{K,j+1}-a^{K, j})(f-U_j)\geq0$, \eqref{eq:diff} gives
	$U_{j+1}\geq U_j$. As in \eqref{eq:one} with $\tau=T$, we then have
	$U_{j+1}\geq\mathcal T_K U_j$. Thus
	\be\label{eq:volt}
	\begin{aligned}
		0\leq &W_K(t,x)-U_{j+1}(t,x)\leq(\mathcal T_K W_K-\mathcal T_K U_j)(t,x)\\
		\leq&\E_{t,x}\!\left[\int_t^T Ke^{-K(s-t)}
		\big(W_K(s,X_s)-U_j(s,X_s)\big)  ds\right].
	\end{aligned}
	\ee
	The first waiting time has density $Ke^{-Ku}$ and is independent of
	the subsequent waiting times. Hence,
	$$
	\int_t^T Ke^{-K(s-t)}\P(S_j\leq T-s)  ds=\P(S_{j+1}\leq T-t).
	$$
	Starting from $W_K-U_0\leq2M_0$, induction in \eqref{eq:volt} gives
	the first inequality in \eqref{eq:repeat}. The second inequality follows from
	$$
	\P(S_j\leq T-t)\leq e^{\beta(T-t)}\E\!\left[e^{-\beta S_j}\right]
	=e^{\beta(T-t)}\left(\frac{K}{K+\beta}\right)^j.
	$$
	Finally, \eqref{eq:factorial} follows
	by integrating the density of the sum of $j$ independent exponential
	random variables of rate $K$.
\end{proof}

If we restart policy iteration at each cap, \eqref{eq:repeat} with
$\beta=K$ gives $\|W_K-U_j\|_\infty\leq2M_0 e^{KT}2^{-j}$. Thus, for
$M_0>0$ and $\eps>0$,
$$
j\ln 2\geq KT+\ln(2M_0/\eps)
\quad\Longrightarrow\quad
\|V-U_j\|_\infty\leq A_0/K+\eps
$$
by \eqref{eq:bias}. Taking $\eps=1/K$ gives the bound $(A_0+1)/K$.

If we carry the policy over to the next cap, we can instead apply
Theorem~\ref{thm:main} to the entire sequence.

\begin{Corollary}\label{cor:repeat}
	Let $0<\kappa_i\uparrow\infty$ and $N_i\in\N$. Starting from the zero
	policy, we perform $N_i$ iterations at each cap $\kappa_i$ and use the
	resulting policy to start the next level. Then the values at the ends of
	the levels converge uniformly
	to $V$ for every problem satisfying Assumption~\ref{ass:data} if and only if
	\be\label{eq:cor.repeatICPI} 
	\sum_{i=1}^\infty N_i\frac{\ln(1+\kappa_i)}{\kappa_i}=\infty.
	\ee 
	In particular, if $\kappa_i=cr^i$ with $c>0$ and $r>1$, one may
	take $N_i=\lceil\kappa_i/i^2\rceil$.
\end{Corollary}
\begin{proof}
	Repeating each $\kappa_i$ exactly $N_i$ times in \eqref{eq:caps} gives
	$$
	\sum_{n=1}^\infty\frac{\ln(1+K_n)}{K_n}=\sum_{i=1}^\infty N_i\frac{\ln(1+\kappa_i)}{\kappa_i}.
	$$
	Since $\|V-V^n\|_\infty$ is nonincreasing, it tends to zero if and only if it does so along the ends of the levels. Then criterion \eqref{eq:cor.repeatICPI} follows from Theorem~\ref{thm:main}.
	For $\kappa_i=cr^i$ with $c>0$ and $r>1$, the stated choice of $N_i$ above make the $i$th term in the right-hand side of \eqref{eq:cor.repeatICPI}  at least $\ln(1+cr^i)/i^2\sim(\ln r)/i$.
\end{proof}

\section{Convergence Rates of ICPI and the Induced Stopping Times}\label{sec:rates}

\subsection{Convergence rate under the weighted supremum norm}

We now prove the error bound for ICPI in Theorem~\ref{thm:rates} Part~(i). In view of \eqref{eq:one}, it is desirable to estimate the expected payoff associated with an arbitrary stopping time using the same discount rate as the one appearing in the policy evaluation. To this end, we first establish the following auxiliary result, which also applies to stopping times depending on the entire history of the Brownian motion.

\begin{Lemma}\label{lem:payoff}
For any given $K>0$ and $\tau\in\mathcal T_{t,T}$, we have
\be\label{eq:payoff}
\begin{aligned}
 &\E_{t,x}\!\left[\int_t^\tau g(s,X_s) ds+
 f(\tau,X_\tau)\mathbf{1}_{\{\tau<T\}}+h(X_T)\mathbf{1}_{\{\tau=T\}}\right]\\
 &\quad\leq \E_{t,x}\bigg[
 e^{-K(\tau-t)}\big(f(\tau,X_\tau)\mathbf{1}_{\{\tau<T\}}+h(X_T)\mathbf{1}_{\{\tau=T\}}\big)+\int_t^\tau e^{-K(s-t)}\big(g(s,X_s)+KV(s,X_s)\big) ds
 \bigg].
\end{aligned}
\ee
\end{Lemma}
\begin{proof}
Applying the optional sampling theorem between $s$ and $\max\{s,\tau\}$ and noting that $V\geq f$ and $V(T,\cdot)=h$, we deduce that, on the $\Fc_s$-measurable event $\{s\leq\tau\}$,
$$
 V(s,X_s)\geq\E_{t,x}\!\left[\left.
 \int_s^\tau g(r,X_r) dr+
 f(\tau,X_\tau)\mathbf{1}_{\{\tau<T\}}+h(X_T)\mathbf{1}_{\{\tau=T\}}
 \ \right|\Fc_s\right].
$$
Multiplying both sides of the above inequality by $Ke^{-K(s-t)}\mathbf{1}_{\{s\leq\tau\}}$, taking expectations and integrating with respect to $s$ from $t$ to $\tau$, we obtain the factor $1-e^{-K(\tau-t)}$ in front of the reward received at the stopping time. As for the running reward, by the boundedness of the integrands and Fubini's theorem, we have
$$
 \int_t^\tau Ke^{-K(s-t)}\int_s^\tau g(r,X_r) dr ds
 =\int_t^\tau(1-e^{-K(r-t)})g(r,X_r) dr .
$$
Then by combining the above and rearranging the discounted terms, we obtain \eqref{eq:payoff}.
\end{proof}

We now establish the convergence rate in Theorem~\ref{thm:rates} Part~(i).

\begin{proof}[{\bf Proof of Theorem~\ref{thm:rates} Part~(i)}]
	Fix an arbitrary $\beta>0$. We first prove by induction that
	\be\label{eq:bn}
	\|V-V^n\|_\beta\leq b_n, \quad \text{with } b_0=\frac{A_0}{\beta} \text{ and }
	b_n=\max\left\{\frac{A_0}{K_n+\beta},
	\frac{K_nb_{n-1}}{K_n+\beta} \right\} \text{ for } n\geq1 .
	\ee
	For $n=0$, recall that the initial policy corresponds to waiting until $T$. For an arbitrary stopping time $\tau$, applying It\^o's formula to the exercise reward from $\tau$ to $T$, we have
	\begin{align*}
		&\E_{t,x}\!\left[\int_t^\tau g(s,X_s) ds+
		f(\tau,X_\tau)\mathbf{1}_{\{\tau<T\}}+h(X_T)\mathbf{1}_{\{\tau=T\}}\right]-V^0(t,x)\\
		&\quad=\E_{t,x}\!\left[\mathbf{1}_{\{\tau<T\}}
		\left(f(T,X_T)-h(X_T)-\int_\tau^T(\Lc f+g)(s,X_s) ds\right)\right]\\
		&\quad\leq A_0(T-t).
	\end{align*}
	Here we have used the fact that the martingale increment has zero conditional expectation given $\Fc_\tau$ and that $\{\tau<T\}\in\Fc_\tau$. Taking the supremum over all stopping times and noting that $u e^{-\beta u}\leq1/\beta$ for $u\geq0$, we obtain the desired estimate for the initial policy.
	
	Let $n\geq1$ and suppose that $\|V-V^{n-1}\|_\beta\leq b_{n-1}$.
	Fix $(t,x)\in\T\times\R^d$ and $\tau\in\mathcal T_{t,T}$.
	Since $V^n(T,\cdot)=h$, \eqref{eq:obstacle} gives
	\be\label{eq:prop.rec.0}
	\begin{aligned}
		&e^{-K_n(\tau-t)}\big[f(\tau,X_\tau)\mathbf{1}_{\{\tau<T\}}
		+h(X_T)\mathbf{1}_{\{\tau=T\}}-V^n(\tau,X_\tau)\big]\\
		&=e^{-K_n(\tau-t)}\mathbf{1}_{\{\tau<T\}}
		\big[ f(\tau,X_\tau)-V^n(\tau,X_\tau)\big]\\
		&\leq e^{-K_n(\tau-t)}\frac{A_0}{K_n}
		\big(1-e^{-K_n(T-\tau)}\big)
		=A_0\int_\tau^T e^{-K_n(s-t)}  ds.
	\end{aligned}
	\ee 
	For $t\leq s\leq\tau$, the induction hypothesis yields
	\be\label{eq:prop.rec.1}
	\begin{aligned}
		&\big[ g(s,X_s)+K_n V(s,X_s) \big]
		-\big[ g(s,X_s)+K_n\max\{f(s,X_s),V^{n-1}(s,X_s)\}\big]\\
		&=K_n\big(V(s,X_s)-\max\{f(s,X_s),V^{n-1}(s,X_s)\}\big)\\
		&\leq K_n\big(V(s,X_s)-V^{n-1}(s,X_s)\big)
		\leq K_n b_{n-1}e^{\beta(T-s)}.
	\end{aligned}
	\ee
	Taking $K=K_n$ in \eqref{eq:payoff} and subtracting \eqref{eq:one}, then combining with \eqref{eq:prop.rec.0} and \eqref{eq:prop.rec.1} gives
	\be\label{eq:prop.rec.3}
	\begin{aligned}
		&\E_{t,x}\!\left[\int_t^\tau g(s,X_s)  ds+
		f(\tau,X_\tau)\mathbf{1}_{\{\tau<T\}}+h(X_T)\mathbf{1}_{\{\tau=T\}}\right]-V^n(t,x)\\
		&\quad\leq\E_{t,x}\!\left[
		K_n b_{n-1}\int_t^\tau e^{-K_n(s-t)}e^{\beta(T-s)}  ds
		+A_0\int_\tau^T e^{-K_n(s-t)}  ds\right].
	\end{aligned}
	\ee
	For $t\leq s\leq T$, we have
	$
	e^{-\beta(T-t)}e^{-K_n(s-t)}
	\leq e^{-\beta(T-t)}e^{-K_n(s-t)}e^{\beta(T-s)}
	=e^{-(K_n+\beta)(s-t)}.
	$
	Thus, by the arbitrary of $\tau$, \eqref{eq:prop.rec.3} tells we have \eqref{eq:value} and \eqref{eq:bn},
	\begin{align*}
		&e^{-\beta(T-t)}\big(V(t,x)-V^n(t,x)\big)\\
		&\leq\sup_{\tau\in\mathcal T_{t,T}}\E_{t,x}\!\left[
		K_n b_{n-1}\int_t^\tau e^{-(K_n+\beta)(s-t)}  ds
		+A_0\int_\tau^T e^{-(K_n+\beta)(s-t)}  ds\right]\\
		&=\frac{\max\{K_n b_{n-1},A_0\}}{K_n+\beta}
		\big(1-e^{-(K_n+\beta)(T-t)}\big)
		=b_n\big(1-e^{-(K_n+\beta)(T-t)}\big)\leq b_n.
	\end{align*}
	Since $V^n\leq V$, taking the supremum over $(t,x)$ gives \eqref{eq:bn}.
	
	Next we improve the bound $b_n$. By the definition of $b_0$ and the fact that $K_0=0$, we have $b_0=A_0/(K_0+\beta)$. Suppose that $b_{n-1}\leq A_0/(K_{n-1}+\beta)$. It then follows from $K_n-K_{n-1}\leq \beta$ that
	$$
	\frac{K_n b_{n-1}}{K_n+\beta}
	\leq \frac{A_0}{K_n+\beta}\frac{K_n}{K_{n-1}+\beta}
	\leq \frac{A_0}{K_n+\beta}.
	$$
	Then \eqref{eq:bn} gives \eqref{eq:rate} by induction. For the particular case of linearly increasing upper bounds, taking $\beta=c$ yields \eqref{eq:linear}. The sharpness of the order of convergence follows from Example~\ref{ex:lower}.
	
\end{proof}

\begin{Remark}
It is worth pointing out that, \eqref{eq:bn} does not require the condition $K_n-K_{n-1}\leq \beta$. Hence, we can still deduce a sufficient condition for convergence from \eqref{eq:bn} without $K_n-K_{n-1}\leq \beta$. Indeed, for any $m<n$, iterating \eqref{eq:bn} backwards to the $m$th step gives
$$
b_n\leq\max\left\{\frac{A_0}{K_{m+1}+\beta},\
b_m\prod_{i=m+1}^n\frac{K_i}{K_i+\beta}\right\}.
$$
To see this, note that the first term in the maximum in \eqref{eq:bn} at each step after the $m$th one is bounded from above by $A_0/(K_{m+1}+\beta)$, and all the subsequent multiplicative factors are bounded by one. Expanding the reciprocal of the product in the above estimate, we see that the product is bounded from above by $(1+\beta\sum_{i=m+1}^n1/K_i)^{-1}$. Consequently, when the upper bounds tend to infinity and the sum of their reciprocals diverges, letting first $n$ and then $m$ tend to infinity yields the convergence of ICPI. To obtain the more general logarithmic criterion, the additional estimates in Section~\ref{sec:window} are needed.
\end{Remark}

In view of \eqref{eq:obstacle} and \eqref{eq:bias}, one may wonder whether the estimate $A_0/K_n$ also applies to the difference between the optimal stopping value and the ICPI value $V^n$. The following example gives a negative answer to this question.

\begin{Example}\label{ex:constant}
	Let $T=8$, $f=h=0$, $g(t)=1-t/4$ and $K_n=n$. A direct calculation gives $A_0=1$ and
	$$
	V^0(t)=\int_t^8(1-s/4) ds=-t+t^2/8\leq0 .
	$$
	It follows from \eqref{eq:PI} that $a^1=1$ everywhere. On the other hand, as the running reward changes sign at time $4$, the accumulated reward starting from time zero attains its maximum at $4$, which gives $V(0)=2$. We have that
	$$
	V^1(0)=\int_0^8e^{-s}(1-s/4) ds=\frac{3+5e^{-8}}4,\quad
	V(0)-V^1(0)=\frac54(1-e^{-8})>1.
	$$
	Hence, the bound $A_0/K_n$ in \eqref{eq:obstacle} and \eqref{eq:bias} may fail for the ICPI error $V-V^n$, even at the first iteration.
\end{Example}

\subsection{Convergence rates for upper bounds with superlinear growth}

We next investigate the rate of convergence when the upper bounds on the stopping intensities grow faster than linearly. In this case, the increments are no longer uniformly bounded. To this end, we shall make use of the estimate over consecutive iterations in \eqref{eq:block}. 

\begin{Proposition}\label{prop:logrates}
Let $K_n=cn\ln^q(n+1)$ with $c>0$. For $0<q<2$, we have $\|V-V^n\|_\infty=O(n^{-1+\eps})$ for any $0<\eps<1$. For $q=2$, there exists a constant $\eta>0$ depending on $c,T$ such that $\|V-V^n\|_\infty=O(n^{-\eta})$.
\end{Proposition}
\begin{proof}
Fix an arbitrary $\theta\in(0,1)$. It follows from \eqref{eq:threshold} and \eqref{eq:decay} that
\be\label{eq:logaux}
 \delta_i\sim\frac{\theta}{ci(\ln i)^{q-1}},\quad
 \sup_{i>m}\delta_i K_iH_i=O(m^{-a}) \; \text{ with }0<a<1-\theta.
\ee
We shall establish by induction the following estimate
\be\label{eq:gamma}
 (V-V^n)(t,x)\leq C n^{-\gamma(t)},\quad n\geq1,
\ee
where $\gamma$ is a positive increasing function to be specified in each of the two cases below. Suppose that \eqref{eq:gamma} holds for all preceding $n-1$ iterations. For any $1\leq m<n$, we deduce from \eqref{eq:block}, \eqref{eq:logaux} and $V^n\leq V$ that
$$
 (V-V^n)(t,x)\sum_{i=m+1}^n \delta_i\leq A_0\sum_{i=m+1}^n \frac{\delta_i}{K_{m+1}}+
\E_{t,x}\left[\int_t^T\big(V(s,X_s)-V^m(s,X_s)\big) ds\right]+C_1 m^{-a},
$$
which together with  the induction hypothesis at $m$ leads to
\be\label{eq:logind}
 (V-V^n)(t,x)\leq\frac{A_0}{K_{m+1}}+
 \frac{C\int_t^T m^{-\gamma(s)} ds+C_1 m^{-a}}
      {\sum_{i=m+1}^n\delta_i},
\ee
where $C_1$ is a constant independent of $C,m,n,t,x$.

{\bf Case (i).} Let $0<q<2$ and $0<\eps<1$. Take
$
\gamma(t)=1-\eps+\frac{\eps t}{2T}, 
m=\lfloor n/2\rfloor.
$
By \eqref{eq:logaux} and the choice of $\gamma$,
\begin{align*}
\sum_{i=m+1}^n\delta_i
&\sim\frac{\theta}{c}(\ln n)^{1-q}\sum_{i=m+1}^n\frac1i
\sim\frac{\theta\ln 2}{c}(\ln n)^{1-q},\\
\int_t^T m^{-\gamma(s)}  ds
&=\frac{2T}{\eps\ln m}\big(m^{-\gamma(t)}-m^{-\gamma(T)}\big)
\leq\frac{2T m^{-\gamma(t)}}{\eps\ln m}.
\end{align*}
Then we further take $0<\theta<\frac{\eps}{2}$ and
$1-\frac{\eps}{2}<a<1-\theta$. For $m=\lfloor n/2\rfloor$ and sufficiently large $n$, we have
$\sum_{i=m+1}^n\delta_i\geq
\frac{\theta\ln 2}{2c}(\ln n)^{1-q}.$
Thus, for $C\geq1$, it follows from \eqref{eq:logind} that
\begin{align*}
	n^{\gamma(t)}(V-V^n)(t,x)
	&\leq \frac{A_0 n^{\gamma(t)}}{K_{m+1}}
	+\frac{Cn^{\gamma(t)}\int_t^T m^{-\gamma(s)}  ds
		+C_1 n^{\gamma(t)}m^{-a}}{\sum_{i=m+1}^n\delta_i}\\
	&\leq \frac{2TC(n/m)^{\gamma(t)}}
	{\eps\ln m\sum_{i=m+1}^n\delta_i}
	+\frac{A_0 n^{\gamma(t)}}{c(m+1)\ln^q(m+2)}
	+\frac{C_1(n/m)^a n^{\gamma(t)-a}}
	{\sum_{i=m+1}^n\delta_i}\\
	&\leq C C_2\frac{(\ln n)^{q-1}}{\ln n}
	+C_3\left(\frac{n^{\gamma(t)-1}}{(\ln n)^q}
	+n^{\gamma(t)-a}(\ln n)^{q-1}\right)\\
	&\leq C C_2(\ln n)^{q-2}
	+C_3\left(\frac{n^{-\eps/2}}{(\ln n)^q}
	+n^{1-\eps/2-a}(\ln n)^{q-1}\right)\leq \frac C2+\frac12\leq C,
\end{align*}
where $C_2,C_3$ are independent of $C,n,t,x$.

{\bf Case (ii).} Let $q=2$. Take
$
\gamma(t)=\frac14 e^{-B(T-t)},\quad
m=\lfloor ne^{-1/\gamma(t)}\rfloor,
$
where $B>0$ will be specified later. Since $0<\gamma(0)\leq\gamma(t)\leq1/4$,
uniformly in $t\in[0,T]$, we have
$\frac mn=e^{-1/\gamma(t)}+O(n^{-1})$, $\ln m\sim\ln n$, 
$\sum_{i=m+1}^n\frac1i=\ln\frac nm+O(m^{-1})\sim\frac1{\gamma(t)}.$
By \eqref{eq:logaux} and the fact that
$\gamma(s)=\gamma(t)e^{B(s-t)}\geq\gamma(t)(1+B(s-t))$ for $s\geq t$,
\be\label{eq:caseii.0} 
\begin{cases}
	&\sum_{i=m+1}^n\delta_i
	\sim\frac{\theta}{c\ln n}\sum_{i=m+1}^n\frac1i	\sim\frac{\theta}{c\gamma(t)\ln n},\\
	&\int_t^T m^{-\gamma(s)}  ds
	\leq m^{-\gamma(t)}\int_t^T
	e^{-B\gamma(t)(s-t)\ln m}  ds=\frac{m^{-\gamma(t)}}{B\gamma(t)\ln m}
	\big(1-e^{-B\gamma(t)(T-t)\ln m}\big)
	\leq\frac{m^{-\gamma(t)}}{B\gamma(t)\ln m}.
\end{cases}
\ee 
Then we further take $\theta=1/2$, $a=3/8$ and $B>64ec$.
For sufficiently large $n$, we have
$$
\sum_{i=m+1}^n\delta_i\geq\frac1{8c\gamma(t)\ln n},\quad \frac{\ln n}{\ln m}\leq2,\quad
\frac nm\leq2e^{1/\gamma(t)},\quad\left(\frac nm\right)^{\gamma(t)}\leq2e, \quad \gamma(t)-a\leq -\frac{1}{8}.
$$
Thus, for $C\geq1$, plugging \eqref{eq:caseii.0} into \eqref{eq:logind} then combining with the above inequalities gives that
\begin{align*}
	n^{\gamma(t)}(V-V^n)(t,x)
	&\leq\frac{A_0n^{\gamma(t)}}{K_{m+1}}
	+\frac{Cn^{\gamma(t)}\int_t^T m^{-\gamma(s)}  ds
		+C_1n^{\gamma(t)}m^{-a}}{\sum_{i=m+1}^n\delta_i}\\
	&\leq\frac{C(n/m)^{\gamma(t)}}
	{B\gamma(t)\ln m\sum_{i=m+1}^n\delta_i}
	+\frac{A_0n^{\gamma(t)}}{c(m+1)\ln^2(m+2)}
	+\frac{C_1(n/m)^a n^{\gamma(t)-a}}
	{\sum_{i=m+1}^n\delta_i}\\
	&\leq\frac{8cC}{B}\left(\frac nm\right)^{\gamma(t)}
	\frac{\ln n}{\ln m}
	+C_4\left(\frac{n^{\gamma(t)-1}}{(\ln n)^2}
	+n^{\gamma(t)-a}\ln n\right)\\
	&\leq\frac{32ec}{B}C
	+C_4\left(\frac{n^{-3/4}}{(\ln n)^2}
	+n^{-1/8}\ln n\right)\leq\frac C2+\frac12\leq C,
\end{align*}

Then combining cases (i), (ii) and taking
$
C=\max\left\{1,\max_{1\leq k<N}k^{\gamma(T)}\|V-V^k\|_\infty\right\}
$
completes the induction in \eqref{eq:gamma}. And,
 $$
\|V-V^n\|_\infty\leq C n^{-\gamma(0)}
=\begin{cases}
C n^{-1+\eps},&0<q<2,\\
C n^{-\eta},\quad \eta=\tfrac14 e^{-BT}>0,&q=2.
\end{cases}
 $$
\end{proof}

\subsection{Convergence of the induced stopping times}

We next show how to construct stopping times for the original problem from the value functions generated by ICPI. 

\begin{Corollary}\label{cor:stop}
For any given $(t,x)$, let us take the continuous versions of the value processes along $X$ and define
$$
\begin{aligned}
 \tau_n&=\inf\{s\in[t,T]:V^n(s,X_s)\leq f(s,X_s)\}\wedge T,\\
 \tau_*&=\inf\{s\in[t,T]:V(s,X_s)=f(s,X_s)\}\wedge T .
\end{aligned}
$$
Then, for each $n$, we have
\be\label{eq:stoprule}
 V^n(t,x)\leq
 \E_{t,x}\!\left[\int_t^{\tau_n}g(s,X_s) ds+
 f(\tau_n,X_{\tau_n})\mathbf{1}_{\{\tau_n<T\}}+h(X_T)\mathbf{1}_{\{\tau_n=T\}}\right]
 \leq V(t,x).
\ee
$\tau_*$ is an optimal stopping time for \eqref{eq:value}. Moreover, under condition \eqref{eq:criterion},
we have $\tau_n\uparrow\tau_*$ almost surely.
\end{Corollary}
\begin{proof}

	Taking $\tau=\tau_n$ in \eqref{eq:loss}, both terms on the
	right-hand side are nonnegative by Lemma~\ref{lem:eval}
	and the definition of $\tau_n$. This, together with
	\eqref{eq:value}, yields \eqref{eq:stoprule}.
	
	Since $V^n\leq V^{n+1}\leq V$, we have
	$\tau_n\leq\tau_{n+1}\leq\tau_*$ almost surely.
	Let $\bar\tau:=\lim_{n\to\infty}\tau_n$. Under
	\eqref{eq:criterion}, on the event $\{\bar\tau<T\}$,
	Theorem~\ref{thm:main} gives
	 $$
	0\leq V(\tau_n,X_{\tau_n})-f(\tau_n,X_{\tau_n})
	\leq (V-V^n)(\tau_n,X_{\tau_n})
	\leq\|V-V^n\|_\infty\longrightarrow0.
	 $$
	By continuity, $V(\bar\tau,X_{\bar\tau})=f(\bar\tau,X_{\bar\tau})$ on $\{\bar\tau<T\}$. Hence, $\tau_*\leq\bar\tau\leq\tau_*$ almost surely.
	
Finally, by the Markov property, $V(s,X_s)$ is the conditional value process in \cite[Proposition~2.3]{EK} with running reward $g(s,X_s)$, obstacle $f(s,X_s)$ and terminal reward $h(X_T)$. Then the optimality of $\tau_*$ follows directly from the proof of that proposition.
\end{proof}

\section{Convergence of the Derivatives of the Value Functions}\label{sec:grad}

\subsection{Proof of Theorem~\ref{thm:rates} Part~(ii)}\label{sec:thmrate.(ii)}

Set $q_n:=a^n(f-V^n)$. Notice that $q_0=0$. For $n\geq1$, we have $q_n=0$ on $\{V^{n-1}>f\}$. On
$\{V^{n-1}\leq f\}$, then \eqref{eq:PI}, \eqref{eq:obstacle} and \eqref{eq:rate}
give
\begin{align*}
 q_n&=K_n(f-V^n)\leq A_0\big(1-e^{-K_n(T-t)}\big)\leq A_0,\\*
 -q_n&=K_n(V^n-f)\leq K_n(V-V^{n-1})
 \leq A_0e^{\beta T}\frac{K_n}{K_{n-1}+\beta}\leq A_0e^{\beta T}.
\end{align*}
In sum,
\be\label{eq:qbound}
-A_0e^{\beta T}\leq q_n(t,x)\leq A_0,\qquad
(t,x)\in\T\times\R^d,\quad n\geq0.
\ee
By taking $\ell=0$ and $\tau=T$ in \eqref{eq:other}, we have
\be\label{eq:mild}
 V^n(t,x)=\E_{t,x}\!\left[h(X_T)+\int_t^T
 \big(g(s,X_s)+q_n(s,X_s)\big)  ds\right].
\ee
For $0\leq t<t+R^2<T$ and $0<r\leq R$, we denote the cylinders as $Q_r(t,x):=(t,t+r^2)\times B_r(x)$.

\begin{Lemma}\label{lem:linear}
For each $n\geq0$, $V^n$ and $D_xV^n$ are continuous on $[0,T)\times\R^d$.
For every $1<p<\infty$ and every $Q_R=Q_R(t_0,x_0)$,
\be\label{eq:polpde}
 V^n\in W^{1,2}_p(Q_R),\; \text{ and }\Lc V^n=-g-q_n\;\text{a.e. in }Q_R.
\ee
For $v\in W^{1,2}_p(Q_R)$ and $0<r<R$,
\be\label{eq:interior}
 \|v\|_{W^{1,2}_p(Q_r)}
 \leq C_{p,r,R}\big(\|v\|_{L^p(Q_R)}+\|\Lc v\|_{L^p(Q_R)}\big).
\ee
If $p>d+2$, then $v,D_xv$ have continuous versions on $\overline{Q_r}$ and
\be\label{eq:embed}
 \sup_{\overline{Q_r}}\big(|v|+|D_xv|\big)
 \leq C_{p,r,R}\|v\|_{W^{1,2}_p(Q_R)}.
\ee
The constants are independent of $(t_0,x_0)$.
\end{Lemma}
\begin{proof}
By Assumption~\ref{ass:data} Part~(i) and \eqref{eq:ell},
$\sigma\sigma^T/2$ is uniformly elliptic and its spatial mean oscillation
on balls of radius $r$ is bounded by $Cr$ uniformly in time.
Extending the coefficients by their endpoint values in time, we obtain
\eqref{eq:interior} for $\partial_t v$ and $D_x^2v$ from
\cite[Lemma~5.2, Remark~5.3 and Corollary~5.14]{KrylovMixed}.
Spatial interpolation on $B_r(x)$ then gives the estimate for $D_xv$.
Also, by multiplying $v$ by a smooth spatial cutoff which is supported in $B_R(x)$ and equal to one on $\overline{B_r(x)}$, and applying \cite[Lemma~10.2]{KR} with both exponents equal to $p$, we reach to \eqref{eq:embed}.

To verify \eqref{eq:polpde}, we fix $p>d+2$ and set $F_j=(g+q_n)\mathbf{1}_{\{|x|\leq j\}}$.
Take $h_j\in\Cc_c^\infty(\R^d)$ such that $h_j\to h$ pointwisely and
$\|h_j\|_\infty\leq\|h\|_\infty$. Since \(F_j+\mathcal Lh_j\in L^p((0,T)\times\mathbb R^d)\), by [16, Theorem 2.1], there exists \(w_j\in W_p^{1,2}((0,T)\times\mathbb R^d)\) satisfying
\[
\mathcal Lw_j=-F_j-\mathcal Lh_j,
\qquad w_j(T,\cdot)=0.
\]
Setting \(u_j:=w_j+h_j\), we obtain
\[
u_j\in W_p^{1,2}((0,T)\times\mathbb R^d),
\quad \mathcal Lu_j=-F_j,
\quad u_j(T,\cdot)=h_j.
\]
By \cite[Lemma~10.2]{KR}, $u_j,D_xu_j$ are bounded and continuous up to
both time endpoints, then  It\^o--Krylov formula
\cite[Remark~2.2]{Krylov} together with the Dominated Convergence Theorem gives
 $$
 u_j(t,x)=\E_{t,x}\!\left[h_j(X_T)+\int_t^T F_j(s,X_s)  ds\right]
\to  V^n(t,x).
 $$
For $R'>R$ with $t+(R')^2<T$, \eqref{eq:interior} now yields
 $$
 \|u_j-u_k\|_{W^{1,2}_p(Q_R)}
 \leq C\big(\|u_j-u_k\|_{L^p(Q_{R'})}+\|F_j-F_k\|_{L^p(Q_{R'})}\big)
\to 0.
 $$
%
Hence, \((u_j)\) is a Cauchy sequence in \(W_p^{1,2}(Q_R)\) and thus converges in this space. The pointwise convergence of \(u_j\) identifies its limit as \(V^n\). Passing to the limit in \(\mathcal Lu_j=-F_j\) yields \(\mathcal LV^n=-g-q_n\) a.e. in \(Q_R\). By \eqref{eq:embed}, \(u_j\) and \(D_xu_j\) converge uniformly on smaller closed cylinders, ensuring the continuity of \(V^n\) and \(D_xV^n\), including at \(t=0\). Since \(p>d+2\) was arbitrary, Hölder’s inequality extends the Sobolev regularity to all \(1<p<\infty\), completing the proof of \eqref{eq:polpde}.
\end{proof}


\begin{proof}[{\bf Proof of \eqref{eq:strong} in Theorem \ref{thm:rates} Part (ii)}]
Fix $1<p<\infty$ and $Q_R=Q_R(t_0,x_0)$ as in Lemma~\ref{lem:linear}.
For $0<r<R$, \eqref{eq:polpde}, \eqref{eq:interior} and \eqref{eq:qbound} give
 $$
 \|V^n\|_{W^{1,2}_p(Q_r)}
 \leq C\big(\|V^n\|_{L^p(Q_R)}+\|g+q_n\|_{L^p(Q_R)}\big)
 \leq C\big(M_0+\|g\|_\infty+A_0e^{\beta T}\big).
 $$
By \eqref{eq:rate}, every weakly convergent subsequence has limit $V$. Thus weak compactness and \eqref{eq:polpde} yield
\be\label{eq:weaksource}
 V^n\to V\ \text{ in }W^{1,2}_p(Q_r),\quad
 q_n=a^n(f-V^n)=-\Lc V^n-g\to q:=-\Lc V-g\ \text{ in }L^p(Q_r).
\ee
By weak closedness, the bounds in \eqref{eq:qbound} also hold for $q$ a.e.

We now show that $\limsup_{n\to\infty}q_n\leq q$ a.e. on $Q_r$.
At each point of $\{V>f\}$, \eqref{eq:rate} gives $V^{n-1}>f$ and thus
$q_n=0$ for all sufficiently large $n$. By \eqref{eq:qbound} and the Dominated
Convergence Theorem, $q_n\to0$ in $L^p(Q_r\cap\{V>f\})$, Hence, \eqref{eq:weaksource}
gives $q=0$ a.e. on $\{V>f\}$. On $\{V=f\}$, apply \cite[Theorem~6.19]{LL}
first to $V-f$ in space and time and then, for a.e. $t$, to each
$\partial_{x_i}(V-f)(t,\cdot)$. This gives
 $$
 \partial_t(V-f)=0,\quad D_x(V-f)=0,\quad D_x^2(V-f)=0
 \quad\text{a.e. on }\{V=f\}.
 $$
Therefore,
\be\label{eq:contact}
 q=-(\Lc f+g)\mathbf{1}_{\{V=f\}}\quad\text{a.e.}
\ee
At any $(t,x)\in Q_r$ with $V(t,x)=f(t,x)$, we have $V^{n-1}\leq f$
and $a^n=K_n$. By \eqref{eq:obstacle} and $h\geq f(T,\cdot)$,
\begin{align*}
 0\leq q_n(t,x)
 &\leq-\E_{t,x}\!\left[\int_t^T K_ne^{-K_n(s-t)}
             (\Lc f+g)(s,X_s)  ds\right]\\
 &=-\E_{t,x}\!\left[\int_0^\infty e^{-u}
       (\Lc f+g)(t+u/K_n,X_{t+u/K_n})\,1_{\{u\leq K_n(T-t)\}}  du\right]\\
        &\to-\E_{t,x}\!\left[\int_0^\infty e^{-u}
       (\Lc f+g)(t,x)\ du\right]=-(\Lc f+g)(t,x).
\end{align*}
This together with \eqref{eq:contact} proves the claimed upper bound.

We have $(q_n-q)^+\to0$ a.e.. The weak convergence in \eqref{eq:weaksource} implies $\int_{Q_r}(q_n-q)\,dt\,dx\to0$. By \eqref{eq:qbound} and the dominated convergence theorem,
\begin{align*}
 \|q_n-q\|_{L^1(Q_r)}
 &=2\int_{Q_r}(q_n-q)^+  dt  dx-\int_{Q_r}(q_n-q)  dt  dx\longrightarrow0,\\
 \|q_n-q\|_{L^p(Q_r)}^p
 &\leq(2A_0e^{\beta T})^{p-1}\|q_n-q\|_{L^1(Q_r)}\longrightarrow0.
\end{align*}
Applying \eqref{eq:interior} to $V^n-V$ now gives
 $$
 \|V^n-V\|_{W^{1,2}_p(Q_{r/2})}
 \leq C\big(\|V^n-V\|_{L^p(Q_r)}+\|q_n-q\|_{L^p(Q_r)}\big)
\to 0.
 $$
A finite covering of $\overline Q$ proves \eqref{eq:strong} for every
$Q\Subset(0,T)\times\R^d$. Since the argument also applies to
$Q_R(0,x)$, taking $p>d+2$ in \eqref{eq:embed} shows that $D_xV$ is
continuous on $[0,T)\times\R^d$.
\end{proof}


\begin{proof}[{\bf Proof of \eqref{eq:gradient} in Theorem \ref{thm:rates} Part (ii)}]
Fix $p>d+2$. We first record the dependence of the gradient estimate on the radius.
Let $z=(t,x)$, $t+r^2<T$ and $v\in W^{1,2}_p(Q_r(z))$ with
$\Lc v\in L^\infty(Q_r(z))$. Set $w(s,y)=v(t+r^2s,x+ry)$. On $Q_1(0,0)$ the rescaled operator
$\Lc_r$ has drift $rb$ and diffusion coefficient $\sigma$, both evaluated
at $(t+r^2s,x+ry)$. Since $r\leq\sqrt T$, the bounds, ellipticity and
spatial Lipschitz constants are uniform in $r,z$. Thus \eqref{eq:embed}
and \eqref{eq:interior} on the unit cylinder give
\begin{align*}
 r|D_xv(t,x)|=|D_yw(0,0)|
 &\leq C\|w\|_{W^{1,2}_p(Q_{1/2}(0,0))}\leq C\big(\|w\|_{L^p(Q_1(0,0))}+\|\Lc_rw\|_{L^p(Q_1(0,0))}\big).
\end{align*}
This together with $\Lc_rw(s,y)=r^2(\Lc v)(t+r^2s,x+ry)$ gives
\be\label{eq:scaled}
 |D_xv(t,x)|\leq C\big(r^{-1}\|v\|_{L^\infty(Q_r(z))}+r\|\Lc v\|_{L^\infty(Q_r(z))}\big).
\ee
Then we apply \eqref{eq:scaled} to $V-V^n$. For $j>n$, the terminal rewards
in \eqref{eq:mild} cancel, so
\begin{align*}
 0\leq V^j(t,x)-V^n(t,x)
 &=\E_{t,x}\!\left[\int_t^T(q_j-q_n)(s,X_s)  ds\right]
 \leq 2A_0e^{\beta T}(T-t).
\end{align*}
Then taking $j\to\infty$ and using \eqref{eq:rate} yields
\be\label{eq:thmrate.deriv0} 
 0\leq V(t,x)-V^n(t,x)
 \leq A_0e^{\beta T}\min\left\{\frac1{K_n+\beta},  2(T-t)\right\}.
\ee 
Fix $(t,x)\in[0,T)\times\R^d$ and take
 $
 r^2=\min\left\{\frac1{K_n+\beta},  \frac{T-t}{2}\right\},
 $
we have $t+r^2<T$. Since $T-s\leq T-t$ on $Q_r(t,x)$, 
\eqref{eq:qbound}, \eqref{eq:weaksource} and \eqref{eq:thmrate.deriv0} together imply
\begin{align*}
 &\|V-V^n\|_{L^\infty(Q_r(t,x))}
 \leq A_0e^{\beta T}\min\big\{(K_n+\beta)^{-1},2(T-t)\big\}
 \leq 4A_0e^{\beta T}r^2,\\*
 &\|\Lc(V-V^n)\|_{L^\infty(Q_r(t,x))}
 =\|q_n-q\|_{L^\infty(Q_r(t,x))}\leq 2A_0e^{\beta T}.
\end{align*}
By substituting these two inequality into \eqref{eq:scaled}, we have that
 $$
 |D_xV(t,x)-D_xV^n(t,x)|
 \leq C\big(r^{-1}r^2+r\big)\leq\frac{2C}{\sqrt{K_n+\beta}}.
 \qedhere
 $$
\end{proof}

\subsection{Sharpness for linear caps}

Example~\ref{ex:lower} establishes the sharpness of \eqref{eq:linear}.
We now show that the gradient error in \eqref{eq:gradient} can be of
order $1/\sqrt n$ on a fixed compact interval at any given time $t_0<T$.

\begin{Example}\label{ex:grad}
Let $d=m=1$, $b=0$, $\sigma=1$, $f=0$ and $K_n=cn$. Take a smooth
nonincreasing function $\chi:\R\to[0,1]$ equal to one on $(-\infty,1]$
and zero on $[2,\infty)$. Set
 $$
 h(x)=\int_0^{\max\{x,0\}}2y\chi(y)  dy,\qquad
 g(t,x)=-\chi(x)-x\chi'(x).
 $$
Then $h$ is bounded and nondecreasing, $h(x)=x^2$ on $[0,1]$,
$g\geq-1$ and $A_0=1$. We first verify that $V(t,x)=h(x)$.
Since $h'$ is Lipschitz and $\tfrac12h''+g=-\mathbf{1}_{\{x<0\}}$
a.e., the It\^o--Krylov formula 
gives
 $$
 \E_{t,x}\!\left[h(X_\tau)+\int_t^\tau g(s,X_s)  ds\right]
 =h(x)-\E_{t,x}\!\left[\int_t^\tau\mathbf{1}_{\{X_s<0\}}  ds\right]
 \leq h(x).
 $$
This bounds the payoff in \eqref{eq:value} from above. Equality is attained
by $\tau=\inf\{s\in[t,T]:X_s\leq0\}\wedge T$, which establishes \(V(t,x)=h(x)\).

Now fix $t_0<T$. We compare $V^n(t_0,\cdot)$ at $0$
and $-B/\sqrt{K_n}$, where $B>0$ will be chosen below. By
\eqref{eq:obstacle}, $V^n+1/{K_n}\geq0$. Take $R>e^{cT/2}$.
For ${K_n}\geq R^2$, \eqref{eq:linear} gives
 $$
 V^n(s,y)\geq h(R/\sqrt {K_n})-\frac{e^{cT}}{{K_n}+c}
 =\frac{R^2}{{K_n}}-\frac{e^{cT}}{{K_n}+c}\geq0,\quad \forall y\geq R/\sqrt {K_n}.
 $$
Taking $\tau=t_0+1/{K_n}\leq T$ in \eqref{eq:one} then combining with $g\geq-1$
and $\max\{0,V^{n-1}\}\geq0$, we obtain
\be\label{eq:eg.0} 
\begin{aligned}
 V^n(t_0,0)+\frac1{K_n}
 &\geq e^{-1}\E_{t_0,0}\!\left[V^n(\tau,X_\tau)+\frac1{K_n}\right]\geq\frac{e^{-1}}{K_n}  \P\big(\sqrt {K_n}(W_\tau-W_{t_0})\geq R\big)
 =:\frac{\delta}{{K_n}},
\end{aligned}
\ee 
since $\sqrt {K_n}(W_\tau-W_{t_0})$ is standard normal and hence
$\delta>0$ is independent of $n$.

Starting from $x=-B/\sqrt {K_n}$, let $\rho=\inf\{s\in[t_0,T]:X_s=0\}\wedge T$.
On $(-\infty,0]$, $V^{n-1}\leq V=0$, so $a^n={K_n}$ and $g=-1$.
By $V^n(\rho,X_\rho)\leq0$ and \eqref{eq:other} with $\ell={K_n}$,
\be\label{eq:eg.1} 
\begin{aligned}
 V^n(t_0,x)+\frac1{K_n}
 &=\E_{t_0,x}\!\left[e^{-{K_n}(\rho-t_0)}
          \left(V^n(\rho,X_\rho)+\frac1{K_n}\right)\right]\\*
 &\leq\frac1{K_n}\E_{t_0,x}\!\left[e^{-{K_n}(\rho-t_0)}
          \right]=\frac1{K_n}\E_{t_0,x}\!\left[e^{-{K_n}(\rho-t_0)}\left(1_{\{\rho<T\}}+1_{\{\rho=T\}}\right)
          \right]\\
          &\leq\frac1{K_n}\left(\E_{t_0,x}\!\left[
 e^{\sqrt{2{K_n}}X_\rho-{K_n}(\rho-t_0)}\right]+e^{-{K_n}(T-t_0)}\right)
 =\frac{e^{-\sqrt2 B}+e^{-{K_n}(T-t_0)}}{{K_n}},
\end{aligned}
\ee 
where the last equality follows by
optional sampling. Now take $B$ so that $e^{-\sqrt2 B}\leq\delta/4$. For all sufficiently
large $n$, $e^{-{K_n}(T-t_0)}\leq\delta/4$ and $B/\sqrt {K_n}\leq1$.
As $V(t_0,\cdot)=0$ on $[-1,0]$, the Mean Value Theorem together with \eqref{eq:eg.0} and \eqref{eq:eg.1} yields
$$
 \sup_{-1\leq y\leq0}|\partial_xV^n(t_0,y)-\partial_xV(t_0,y)|
 \geq\frac{V^n(t_0,0)-V^n(t_0,-B/\sqrt {K_n})}{B/\sqrt {K_n}}
 \geq\frac{\delta}{2B\sqrt {K_n}}.
$$
\end{Example}
\ \\
\textbf{Acknowledgements}: Zhenhua Wang is supported by Shandong Excellent Young Scientists Fund Program (Overseas) under grant No. 2025HWYQ–022 and National Natural Science Foundation of China (NSFC) under grant No.12501659.


\end{document}